\documentclass[11pt]{article}
\usepackage{etoolbox}
\makeatletter
\patchcmd{\thebibliography}
{\list}
{\small          
	\setstretch{1.2}
	\list}
{}{}
\makeatother
\usepackage{setspace}
\usepackage{tikz}
\usepackage{float}
\definecolor{myPurple}{RGB}{109,90,207}
\definecolor{myGreen}{RGB}{4,130,67}
\definecolor{myGold}{RGB}{253,177,71}
\definecolor{myBurgundy}{RGB}{63,1,44}
\definecolor{myTeal}{RGB}{8,119,127}
\definecolor{myCream}{RGB}{255,216,177}
\definecolor{myOrange}{RGB}{225,119,1}
\usetikzlibrary{arrows.meta,bending,calc}
\tikzset{
	ball3Donly/.style={
		circle, minimum size=1.4cm,
		shading=ball,
		ball color=myPurple,
		draw=myPurple
	}
}
\pgfmathsetmacro{\wNear}{2.0pt}
\pgfmathsetmacro{\wMid}{1.3pt}
\pgfmathsetmacro{\wFar}{0.7pt}
\pgfmathsetmacro{\bend}{6mm}
\usepackage[latin1]{inputenc}
\usepackage[english]{babel}
\usepackage{amsmath}
\usepackage{amsthm}
\usepackage{cite}
\usepackage{amsfonts}
\usepackage{amssymb}
\usepackage{mathrsfs}
\usepackage{graphicx}
\usepackage{colortbl,dcolumn}
\usepackage{marvosym}
\usepackage{paralist}
\usepackage{xcolor}
\usepackage{subcaption}
\usepackage{adjustbox}
\usepackage{enumitem}
\usepackage{booktabs,tabularx}
\usepackage[colorlinks,citecolor=blue,
linkcolor=blue,hypertexnames=false]{hyperref} 
\allowdisplaybreaks
\usepackage{graphicx}
\usepackage{caption}
\usepackage{amsthm}

\newtheorem{lemma}{\bf Lemma}[section]
\newtheorem{mainthm}{Theorem}

\newtheorem{proposition}{\bf Proposition}[section]

\newtheorem{remark}{\bf Remark}[section]
\newtheorem{example}{\bf Example}
\numberwithin{equation}{section}

\allowdisplaybreaks
\newtheorem{theorem}{Theorem}[section]

\theoremstyle{remark}

\newcommand{\Z}{\mathbb Z}\newcommand{\R}{\mathbb R}
\newcommand{\C}{\mathbb C}\newcommand{\T}{\mathbb T}

\DeclareMathOperator{\dist}{dist}

\allowdisplaybreaks
\theoremstyle{remark}

\newcommand{\A}{\mathcal A}

\newcommand{\e}{\varepsilon}
\newcommand{\av}[1]{\langle #1\rangle}

\newcommand{\Id}{\mathrm{Id}}
\DeclareMathOperator{\diag}{diag}

\DeclareMathOperator{\ord}{ord}
\DeclareMathOperator{\rank}{rank}
\DeclareMathOperator{\Crit}{Crit}

\hypersetup{pdftitle={Proof of the Poincar\'e resonance conjecture},pdfauthor={Zhicheng Tong, Yuxuan Qin, Yong Li}}
\begin{document}
\title{{\sl Proof of the Poincar\'e resonance conjecture}}
\author{Zhicheng Tong\thanks{School of Mathematics, Jilin University, Changchun 130012, P. R.  China. Email:~\href{mailto:tongzc25@jlu.edu.cn}{\nolinkurl{tongzc25@jlu.edu.cn}}}
    \and
    Yuxuan Qin\thanks{School of Mathematics and Statistics, Northeast Normal University,
    Changchun, 130024, P.R. China. Email:~\href{mailto:yxqin888@nenu.edu.cn}{\nolinkurl{yxqin888@nenu.edu.cn}}}
    \and
    Yong Li\thanks{School of Mathematics, Jilin University, Changchun 130012, P. R.  China;   Center for Mathematics and Interdisciplinary Sciences,  Northeast  Normal  University, Changchun 130024, P. R. China. Email:~\href{mailto:liyong@jlu.edu.cn}{\nolinkurl{liyong@jlu.edu.cn}}}
}
\date{}
\maketitle

\begin{abstract}
We give a complete proof of the \textit{Poincar\'e resonance conjecture}.
To this end, we develop a new framework that replaces convexity by Kolmogorov's nondegeneracy condition, which allows for nonconvex integrable Hamiltonians.
Our main contribution is the first proof of the $m_0+1$ bound for arbitrary resonance multiplicity $m_0$ and arbitrary real analytic perturbations.
More precisely, consider a real analytic Hamiltonian $H_\varepsilon=h(I)+\varepsilon P(q,I,\varepsilon)$ with $n$ degrees of freedom and $\det h_{II}\ne0$.
For every $1\leqslant m_0<n$ and every sufficiently small $\varepsilon>0$, at least $m_0+1$ geometrically distinct real analytic invariant $(n-m_0)$-tori persist with the original frequency on a set of asymptotically full measure in a fixed local chart of the resonant frequency domain.
The same framework also yields the simultaneous persistence of at least $2^{m_0}$ such tori whenever, for almost every resonant frequency, the Hessian of the first-order average with respect to the slow angles has corank at most one at each critical point.
\vspace{2mm}
\end{abstract}

\tableofcontents

\section{Introduction}
\subsection{The Poincar\'e resonance conjecture}
In his 1890 memoir on the three-body problem, Poincar\'e~\cite[p.~105]{Poi90} asked whether periodic solutions of a prescribed period $T$ still exist after a small perturbation.\footnote{``Je me propose de rechercher s'il existe encore des solutions p\'eriodiques de p\'eriode $T$ lorsque $\mu$ n'est plus \'egal \`a $0$.''}
This question is part of Poincar\'e's \textit{fundamental problem of dynamics} (see Poincar\'e~\cite[Sections~13 and~42]{Poi92} and Arnold~\cite[Appendix~8]{Arn89}).
More generally, let $m_0$ be the rank of the resonance lattice of an invariant $n$-torus of an integrable Hamiltonian system.
In suitable coordinates its frequency vector is $(\omega,0)$, where $\omega\in\R^m$ is nonresonant and $m=n-m_0$.
The torus is foliated by invariant $m$-tori of frequency $\omega$.
How many geometrically distinct $m$-tori persist with the same frequency under a small Hamiltonian perturbation?
For $m=1$, preserving the frequency amounts to preserving the period.

Under a convexity assumption on the integrable Hamiltonian, the \textit{Poincar\'e resonance conjecture} predicts the following two lower bounds for most resonant families of multiplicity $m_0$ (see Kappeler--P\"oschel~\cite{KP03}, Corsi--Gentile~\cite{CG17} and Niu--Wang--Li~\cite{NWL23}).
\begin{itemize}
\item[(i)] \textit{Degenerate case.} At least $m_0+1$ geometrically distinct invariant $m$-tori persist with the original frequency under any sufficiently small perturbation.

\item[(ii)] \textit{Nondegenerate case.} At least $2^{m_0}$ such tori persist under a generic small perturbation.
\end{itemize}

We prove both bounds for every $1\leqslant m_0<n$ under Kolmogorov's nondegeneracy condition on the integrable Hamiltonian.
For any fixed real analytic perturbation and every sufficiently small $\e>0$, the $m_0+1$ bound holds on a set of asymptotically full measure in a fixed local chart of the resonant frequency domain.
We impose no nondegeneracy condition on the perturbation at any order.

The two lower bounds have a common origin.
The leaves of the unperturbed torus are parametrized by a slow angle $b\in\T^{m_0}$.
Averaging the first-order perturbation over each leaf defines a function $V$ of $b$.
By the Lusternik--Schnirelmann theorem (see Fonda~\cite[Theorem~1]{Fon19}), $V$ has at least $m_0+1$ critical points.
If all its critical points are nondegenerate, the Morse inequalities yield at least $2^{m_0}$ (see Milnor~\cite[Theorem~5.2]{Mil63}).
The difficulty is to obtain the same lower bounds for geometrically distinct invariant tori of the perturbed system.
We establish the $2^{m_0}$ bound provided that, for almost every frequency, the Hessian of $V$ has corank at most one at each critical point.

In the periodic case, Poincar\'e~\cite[pp.~105--110]{Poi90} continued the orbits corresponding to nondegenerate critical points of $V$.
He also observed that, in two degrees of freedom, a zero of odd multiplicity of $V'$ suffices for continuation.
In arbitrary dimension, Bernstein--Katok~\cite{BK87} obtained at least $n=m_0+1$ geometrically distinct periodic orbits for small perturbations of a strictly convex integrable Hamiltonian.

For quasi-periodic motions, Treshch\"ev~\cite{Tre91} proved the persistence of the lower-dimensional tori corresponding to nondegenerate critical points satisfying a hyperbolicity condition.
Cheng--Wang~\cite{CW99} established the $2^{m_0}$ bound under genericity assumptions.
Assuming that $V$ is Morse throughout the resonant surface, Cong--K\"upper--Li--You~\cite{CKLY00} obtained $2^{m_0}$ families of invariant tori under Kolmogorov's nondegeneracy condition and the additional assumption that the Hessian of the integrable Hamiltonian is nonsingular when restricted to the resonant directions.
Li--Yi~\cite{LY03} removed this additional assumption and established a quasi-periodic Poincar\'e theorem for nondegenerate relative equilibria.
For the $2^{m_0}$ bound in multi-scale Hamiltonian systems, see Qian--Ji--Li~\cite{QJL23}. Qian--Li--Yang~\cite{QLY24} studied the same problem under higher-order nondegeneracy conditions on the perturbation.

Although $m_0+1\leqslant 2^{m_0}$, the $m_0+1$ bound in the degenerate case is \textit{substantially more difficult} to establish.
Indeed, $V$ may be constant, in which case every point of $\T^{m_0}$ is critical and the first-order equation singles out no leaf.
Even for a nonconstant $V$, the Hessian $V_{bb}$ may vanish on the entire critical set.

At a simple resonance both conjectured bounds are equal to two.
For a convex integrable Hamiltonian, Cheng~\cite{Che96} proved that at least one torus of codimension one persists with a prescribed relatively Diophantine frequency under any sufficiently small analytic perturbation.
In the completely degenerate case, Cheng--Zhou~\cite{CZ21} also established existence in codimension one.
As for the number of surviving tori, Cheng~\cite{Che99} showed that, for $n>2$, at least two tori of codimension one persist on a subset of positive measure of the simple resonant surface.

For nonconvex integrable Hamiltonians, Plotnikov--Kuznetsov~\cite{PK11} announced a persistence theorem in codimension one under a saddle condition.
In the case of a nonconvex quadratic Hamiltonian with a perturbation depending only on the angles, Corsi--Feola--Gentile~\cite{CFG13} obtained a torus of codimension one with a prescribed Bryuno frequency.
Trujillo~\cite{Tru25} proved that, for nonconvex integrable Hamiltonians satisfying additional sign conditions on the Hessian, at least one analytic invariant torus of prescribed Diophantine frequency persists under every sufficiently small analytic perturbation, regardless of the resonance multiplicity.

For quasi-periodically forced rotators, the analogous problem is to find a response solution, i.e., a quasi-periodic solution with the same frequency vector as the forcing.
Under the Bryuno condition on this vector, Corsi--Gentile~\cite{CG12,CG17} proved existence for a single rotator under arbitrary sufficiently small analytic forcing and for any number of rotators when the forcing is even in the fast angles.
For a completely degenerate oscillator with Diophantine forcing frequency, Ma--Xu~\cite{MX23} obtained the following alternative.
Either an analytic family of response solutions persists for all sufficiently small parameters, or there is at least one response solution for every such parameter and a second one for uncountably many of them.

The $2^{m_0}$ bound also arises for the forced system $\ddot\beta=-\e\partial_\beta f(\omega t,\beta)$, $\beta\in\T^{m_0}$, with $f$ real analytic and periodic in all the angles.
Fix a Diophantine frequency $\omega$ and suppose that the average of $f$ over the fast angles is Morse with simple Hessian spectrum at each critical point.
By Xing--Li--Ji~\cite{XLJ26}, for each such point there is a response solution converging uniformly to it as $\e\to0^+$ through a set of density one at zero.
The intersection of these finitely many sets still has density one at zero.
Hence, by the Morse inequalities (for the count on the torus, see Arnold~\cite[p.~421]{Arn89}), at least $2^{m_0}$ distinct response solutions coexist for all sufficiently small $\e$ in this intersection.

As for the degenerate case of the resonance conjecture,
Niu--Wang--Li~\cite{NWL23} obtained at least $m_0+1$ weak KAM
solutions associated with relative equilibria under uniform
convexity of the integrable Hamiltonian.
For the classical resonance problem, however, it remained
\textit{unclear} whether the same lower bound holds for geometrically
distinct invariant tori of the original frequency in the case
of arbitrary resonance multiplicity.
We summarize the main contributions of this paper below.
\begin{itemize}
\item[(I)] In Theorem~\ref{thm:main} we establish the $m_0+1$ bound for geometrically distinct invariant tori of the original Hamiltonian flow, allowing the integrable part to be \textit{nonconvex}.

\item[(II)] For $m\geqslant2$, Theorem~\ref{thm:quant} also provides an \textit{exponential} estimate for the exceptional perturbation parameters at almost every fixed frequency.

\item[(III)] In Theorem~\ref{thm:weak} we further allow the Hessian of the integrable Hamiltonian to be \textit{singular} under a local cohomological condition on the action variables.

\item[(IV)] Theorem~\ref{thm:corank} establishes the $2^{m_0}$ bound under the corank condition on the averaged perturbation, even when the Hessian of the integrable Hamiltonian is singular (under the hypotheses of Theorem~\ref{thm:weak}).
\end{itemize}   

\subsection{Main results}

Write $r=m_0$ for the multiplicity of the resonance. Let $\T=\R/(2\pi\Z)$, $m,r\geqslant1$ and $n=m+r$.
In integer symplectic coordinates adapted to the resonance lattice, consider
\begin{equation}\label{eq:ham}
 H_\e(x,\beta,I)=h(I)+\e P(x,\beta,I,\e),\quad
 (x,\beta,I)\in\T^m\times\T^r\times D_I ,
\end{equation}
where $D_I\subset\R^n$ is open.
The functions $h$ and $P$ are real analytic, with holomorphic extensions to complex neighborhoods of the compact sets under consideration, including $\e=0$.
Let $B$ be a bounded box in $\R^m$. We first assume that on a neighborhood of $\overline B$ there is a real analytic mapping $I_*$ with values in $D_I$ such that
\begin{equation}\label{eq:twist}
 h_I(I_*(\omega))=(\omega,0),\quad
 \det h_{II}(I_*(\omega))\ne0 .
\end{equation}
Fix one such local inverse of the frequency mapping.
When $\omega\in B$ is nonresonant, the full frequency $(\omega,0)$ has precisely the prescribed $r$ independent resonances.
The perturbation is fixed before the smallness threshold for $\e$ is chosen.

For a periodic function, $\av{\cdot}$ denotes the normalized integral over the fast torus.
Our convention is $X_H=(H_I,-H_{(x,\beta)})$, and we put $D_\omega=\omega\cdot\partial_\theta$.
We seek embeddings of the form
\begin{equation}\label{eq:embedding}
 \begin{aligned}
 K(\theta)&=(\theta+u(\theta),b+v(\theta),I_*(\omega)+p(\theta)),\\
 D_\omega K&=X_{H_\e}(K),\quad \av{u}=\av{v}=0,\quad \theta\in\T^m .
 \end{aligned}
\end{equation}
The angular displacements are periodic lifts. In particular $b$ is the mean of the slow angle modulo $2\pi\Z^r$ in the original coordinates of \eqref{eq:ham}.

\begin{mainthm}\label{thm:main}
Assume \eqref{eq:twist}. For every sufficiently small $\e>0$ there exists a measurable set $B_\e\subset B$ of nonresonant frequencies such that
\[
          |B\setminus B_\e|\to0,\quad \e\to0^+ .
\]
For each $\omega\in B_\e$, the Hamiltonian \eqref{eq:ham} admits at least $r+1$ real analytic embeddings \eqref{eq:embedding} with pairwise distinct images.
They can be chosen so that
\[
 \sup_{\omega\in B_\e}\max_{1\leqslant j\leqslant r+1}
 \big(\|u_j\|_{C^1}+\|v_j\|_{C^1}+\|p_j\|_{C^1}\big)\to0,\quad \e\to0^+ .
\]
\end{mainthm}

Put $V(b,z)=\av{P(x,b,z,0)}_x$. Theorem~\ref{thm:main} applies even when
\[
 V_{bb}(b,I_*(\omega))=0\quad\text{whenever }V_b(b,I_*(\omega))=0 .
\]
The slow action block of $h_{II}$ in \eqref{eq:twist} may itself be singular or indefinite.
On compact subcharts the frequency measure is equivalent to the induced $m$-dimensional measure on the resonant surface, as shown in Section~\ref{sec:surface}.

In Theorem~\ref{thm:main} we fix $\e$ and estimate the measure of $B\setminus B_\e$.
If we fix $\omega$ instead, how large is the set of parameters $\e$ for which $\omega\notin B_\e$?
For perturbations of a normally elliptic invariant torus, Jorba--Villanueva~\cite{JV97} obtained an exponentially small exceptional set of parameters at fixed internal frequencies.
In the resonant case, Gentile~\cite{Gen07} proved that a torus with a prescribed Bryuno frequency persists for a set of parameters of density one at zero under suitable nondegeneracy and spectral conditions on the averaged perturbation.
For almost every fixed frequency, we obtain an exponentially small exceptional set for the simultaneous persistence of $r+1$ tori without any such condition on the perturbation.

To state the estimate, let $m\geqslant2$ and write $|k|_1=\sum_{i=1}^m|k_i|$ and $\langle k\rangle=1+|k|_1$ for $k\in\Z^m$.
For a nonresonant frequency $\omega$ we denote by $n_\omega(s)$ the first Fourier order at which $|k\cdot\omega|$ is at most $s$, namely
\[
 n_\omega(s)=\min\{\langle k\rangle:0\ne k\in\Z^m,\ |k\cdot\omega|\leqslant s\},\quad s>0 .
\]
The minimum exists by rational approximation of the ratio of two components of $\omega$.
For $\gamma>0$ and $\kappa>m-1$ let
\[
 \mathcal D(\gamma,\kappa)=\{\omega\in B: |k\cdot\omega|\geqslant\gamma\langle k\rangle^{-\kappa}
 \text{ for all }0\ne k\in\Z^m\}.
\]

\begin{mainthm}\label{thm:quant}
Under the assumptions of Theorem~\ref{thm:main}, let $m\geqslant2$ and fix $\gamma>0$ and $\kappa>m-1$.
The sets $B_\e$ can be chosen measurably in $(\omega,\e)$ so that for almost every $\omega\in B$ there exist $C,c,a_0>0$ satisfying
\begin{equation}\label{eq:arith}
 \frac{1}{a}\big|\{\e\in(0,a):\omega\notin B_\e\}\big|
 \leqslant C\exp\big(-c\,n_\omega(C\sqrt a)\big),\quad 0<a<a_0 .
\end{equation}
In particular, for each $0<\rho<1/(2(m-1))$ the left-hand side is bounded by $C_{\omega,\rho}\exp(-c_{\omega,\rho}a^{-\rho})$ for all sufficiently small $a>0$.

Up to a null set, $\mathcal D(\gamma,\kappa)$ is covered by countably many compact sets $E$ on each of which the constants in \eqref{eq:arith} are uniform.
For each such $E$ there exists a measurable set $\mathcal G\subset E\times(0,a_0)$ on which the $r+1$ tori of Theorem~\ref{thm:main} persist simultaneously.
Its sections $\mathcal G_\e=\{\omega:(\omega,\e)\in\mathcal G\}$ and $\mathcal G^\omega=\{\e:(\omega,\e)\in\mathcal G\}$ satisfy $\mathcal G_\e\subset B_\e$ and
\begin{equation}\label{eq:pure}
 \begin{aligned}
 |E\setminus\mathcal G_\e|&\leqslant C\exp(-c\e^{-1/(2\kappa)}), &&0<\e<a_0,\\
 |(0,a)\setminus\mathcal G^\omega|&\leqslant Ca\exp(-c a^{-1/(2\kappa)}), &&\omega\in E,\quad 0<a<a_0 .
 \end{aligned}
\end{equation}
\end{mainthm}

For $m=1$ the nonzero unshifted divisors at a fixed $\omega\ne0$ are bounded away from zero.
In this case the construction applies for all sufficiently small positive parameters at that frequency.
For $m\geqslant2$, the exponent in \eqref{eq:pure} can be increased, for instance if $V_{bb}$ vanishes at every critical point of $V(\cdot,I_*(\omega))$ for all $\omega$ in the interior of $B$ (see Proposition~\ref{prop:flatV}).

In Theorems~\ref{thm:main} and~\ref{thm:quant} we have retained Kolmogorov's nondegeneracy condition on $h$.
Li--Yi~\cite{LY05} allowed $h_{II}$ to be singular under a R\"ussmann-type condition on the resonant surface, assuming nondegeneracy of the relative equilibria.
Han--Li--Yi~\cite{HLY06} treated properly degenerate Hamiltonians for which the restriction of $h_{II}$ to the resonant directions may also be singular.
In their application to resonant tori, the averaged perturbation admits a real analytic family of nondegenerate critical points.

Our next result allows the integrable Hamiltonian and the averaged perturbation to be degenerate simultaneously.
Under \eqref{eq:twist}, the formal equations determine the mean action order by order once the mean slow angle is fixed.
Since this may fail when $h_{II}$ is singular, we vary both means and impose a local cohomological condition in the action variables.

Suppose now that $I_*\colon B\to D_I$ is measurable with image in a compact subset of $D_I$.
For almost every $\omega$ assume that $z_*=I_*(\omega)$ is an isolated critical point of
\[
 f_\omega(z)=h(z)-h(z_*)-(\omega,0)\cdot(z-z_*) .
\]
Choose a small closed ball $D$ centered at $z_*$ with no other critical point in a neighborhood of $D$, and with the zero level transverse to its boundary, allowing the intersection to be empty.
Then take $\delta>0$ so small that the restriction to the boundary has no critical point where $|f_\omega|\leqslant3\delta$.
Put $D_\pm=\{z\in D:f_\omega(z)<\pm\delta\}$.
For each integer $j\geqslant0$, let $H^j(D_+,D_-;\R)$ denote the $j$th singular cohomology group of $D_+$ relative to $D_-$ with real coefficients.
We assume that
\begin{equation}\tag{AC0}\label{eq:AC0}
             H^j(D_+,D_-;\R)\ne0\quad\text{for some }j .
\end{equation}
Here $D$, $\delta$ and $j$ may depend on $\omega$.

\begin{mainthm}\label{thm:weak}
With the preceding hypotheses on $I_*$ and $f_\omega$ in place of the real analytic inverse and the nondegeneracy condition in \eqref{eq:twist}, the conclusions of Theorems~\ref{thm:main} and~\ref{thm:quant} hold with respect to Lebesgue measure on $B$.
In particular, nonzero local degree of $\nabla f_\omega$ at the isolated critical point suffices for \eqref{eq:AC0}.
\end{mainthm}

In Section~\ref{sec:singular-examples} we exhibit an example with zero local degree satisfying \eqref{eq:AC0}.
We also show that isolation alone cannot ensure persistence, even if every critical point of the averaged perturbation is nondegenerate.

To obtain the second bound in the conjecture, we allow one degenerate direction in the slow angles at each critical point of $V$.

\begin{mainthm}\label{thm:corank}
Assume \eqref{eq:twist} or the hypotheses of Theorem~\ref{thm:weak}.
Suppose that for almost every $\omega\in B$,
\begin{equation}\label{eq:corank}
 V_b(b,I_*(\omega))=0\quad\Rightarrow\quad
 \rank V_{bb}(b,I_*(\omega))\geqslant r-1,\quad b\in\T^r .
\end{equation}
Then the conclusions of Theorem~\ref{thm:main} and, for $m\geqslant2$, Theorem~\ref{thm:quant} hold with $2^r$ in place of $r+1$ throughout.
In particular, for $m\geqslant2$ the estimates \eqref{eq:arith} and \eqref{eq:pure} hold for the simultaneous persistence of all $2^r$ tori.
\end{mainthm}

For $r=1$ the two bounds coincide and \eqref{eq:corank} is automatic.
For $r\geqslant2$ this condition allows both isolated degenerate critical points and entire critical circles.
In particular, it includes the generic case in which $V(\cdot,I_*(\omega))$ is Morse for almost every $\omega$.
We specify this genericity in Section~\ref{sec:extra}.

\subsection{Proof strategy}

How can one distinguish the $r+1$ invariant tori when the averaged perturbation is constant in the slow angles?
Even if the tori approach the same unperturbed torus, their mean slow angles or mean actions may differ at some higher order in the perturbation parameter.
We therefore prescribe both means in the original coordinates and denote them by $b$ and $z$, respectively.
Keeping $z$ as an independent variable also allows us to treat the singular Hessian in Theorem~\ref{thm:weak}.

For fixed $\omega$ we formally solve the embedding equation up to a constant vector and reduce its linearization to a constant matrix. The vector vanishes precisely at the critical points of the formal action
\[
 W(\e,b,z)=f_\omega(z)+\e V(b,z)+\sum_{j\geqslant2}\e^jW_j(b,z).
\]
The first dependence on $b$ may occur at an arbitrarily high order.
We seek critical points of $W$ in real formal Puiseux series, allowing fractional powers of $\e$.
If the constant terms of the critical branches take infinitely many values, we can select $r+1$ distinct branches directly.
Otherwise we prescribe one angular coordinate at each of $r$ equally spaced times along the descent flow of a finite truncation. The relative class in \eqref{eq:AC0} forces a trajectory meeting all these conditions while remaining in a fixed band. Taking exponentially long time intervals produces $r+1$ approximate critical points. If the drop between two successive points were smaller than every power of the parameter, the intervening prescribed angle would occur in the constant term of a formal branch, contrary to its choice. We thus obtain formal branches with distinct critical values.

The two bounds coincide for $r=1$. To obtain the $2^r$ bound in Theorem~\ref{thm:corank} for $r\geqslant2$, we first solve the critical point equations in $r-1$ transverse angular directions.
At $z=I_*(\omega)$ the remaining first-order equation is the vanishing of the derivative of a function of one variable.
Let $N$ be the number of isolated critical points at which this derivative changes sign and $L$ the number of critical circles.
A small Morse perturbation of the average shows that $N+2L\geqslant2^r$.
For the original action we apply the one-angle count on each critical circle.
Near each isolated extremum of the reduced function, we extend the reduced action to an auxiliary circle and apply the same count. The added extremum contributes only one formal critical value.

For both counts we use one fixed point equation for the embedding and a frame along it. Following Alazard--Shao~\cite{AS26,AS25}, we separate products in which a single Fourier frequency dominates. The remaining terms have enough decay to compensate for two successive divisions by small divisors. We obtain the constant matrix of the linearized equation by averaging. Its eigenvalues and their differences determine the divisors in the two equations.

We prescribe the roots of the common characteristic polynomial and regularize only the reciprocal of the resulting determinant. Each nonzero root $\zeta$ produces a shift $\Delta=\mathrm i\zeta$ in $k\cdot\omega-\Delta$. We solve for the means and the root coordinates together, including the polynomial identity among the equations.
After writing $\e=\tau^Q$ with a common Puiseux denominator $Q$, we select a square system and solve it by contraction.
The residual $F$ of the full system vanishes to every order at zero, but the cutoffs may prevent holomorphy there.

We bound $\partial_{\bar\tau}F$ by the Fourier tail and use a single Cauchy integral to approximate $F$ by a holomorphic function with a zero of high order. At auxiliary frequencies close to rational vectors, the three-circles theorem propagates smallness through a succession of annuli and a sector. Returning to the prescribed frequency, we use boundary uniqueness to continue the identity $F=0$ along a circular arc to the real parameter, even when several spectral shifts become real together.

For $m\geqslant2$ and $0<\e\leqslant a$ the spectral shifts along the arcs are bounded by $C\sqrt a$.
Thus the first possible exclusion has Fourier order at least $n_\omega(C\sqrt a)$.
An additional Fourier weight allows an exponential decrease of the divisor thresholds starting at this order.
Estimating both sections of the exceptional set yields \eqref{eq:arith} and \eqref{eq:pure}.

\section{Proof of main results}\label{sec:proofs}

\subsection{Proof of Theorems~\ref*{thm:main}, \ref*{thm:quant}, \ref*{thm:weak} and~\ref*{thm:corank}}\label{sec:joint}

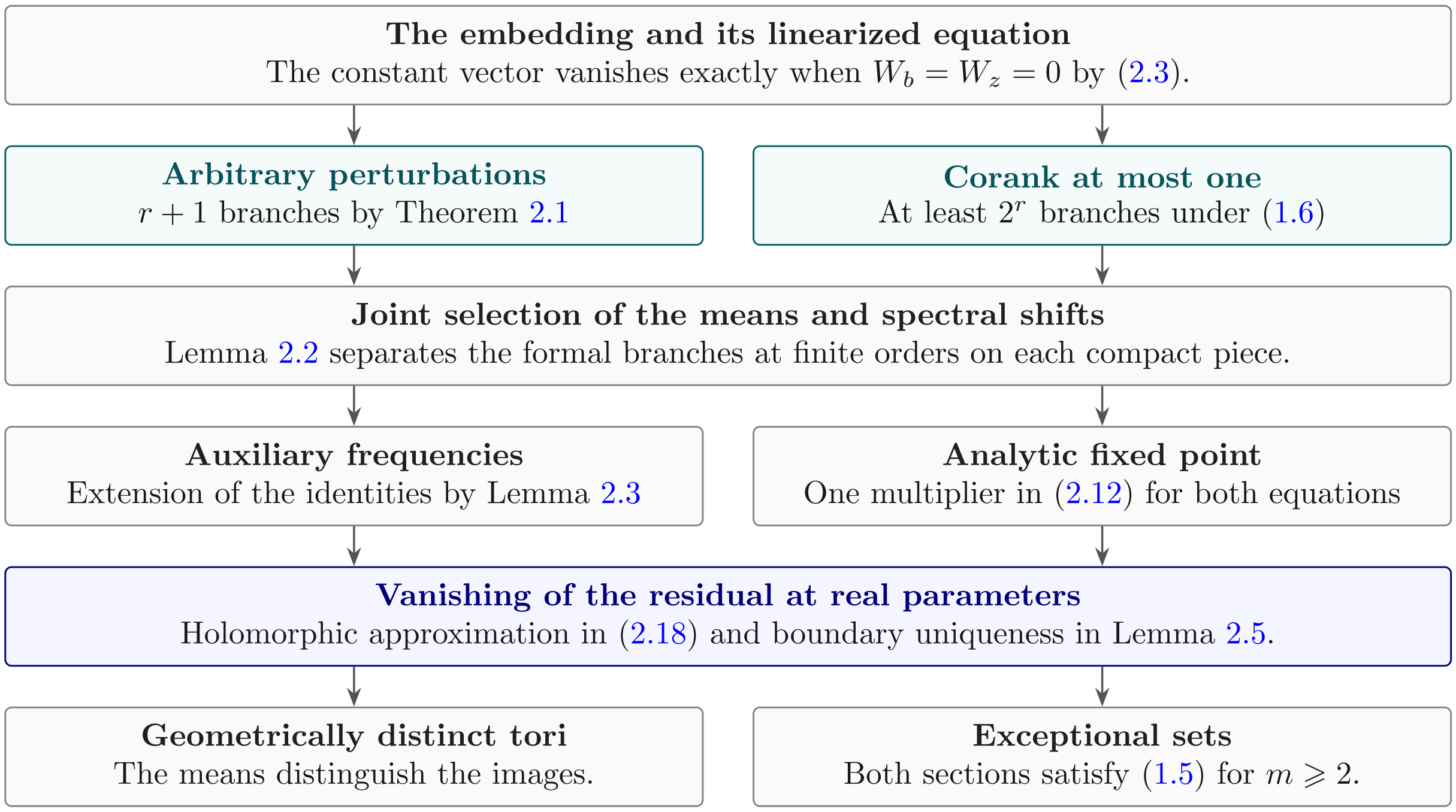
\begin{figure}[H]
\centering
\begin{tikzpicture}[x=1cm,y=1cm,>=Stealth,
  base/.style={draw=black!48,fill=black!2,line width=.55pt,rounded corners=2pt,
               minimum height=1.09cm,inner sep=3pt},
  wide/.style={base,minimum width=15.96cm},
  half/.style={base,minimum width=7.7cm},
  link/.style={->,line width=.65pt,draw=black!67},
  head/.style={font=\small\bfseries,text=black!88},
  detail/.style={font=\small,text=black!91}]
  \node[wide] (mean) at (0,0) {};
  \node[head] at (0,.21) {The embedding and its linearized equation};
  \node[detail] at (0,-.21) {The constant vector vanishes exactly when $W_b=W_z=0$ by \eqref{eq:KA8}.};
  \node[half,draw=myTeal!80!black,fill=myTeal!4] (basecount) at (-4.13,-1.55) {};
  \node[head,text=myTeal!70!black] at (-4.13,-1.34) {Arbitrary perturbations};
  \node[detail] at (-4.13,-1.76) {$r+1$ branches by Theorem~\ref{thm:FC}};
  \node[half,draw=myTeal!80!black,fill=myTeal!4] (more) at (4.13,-1.55) {};
  \node[head,text=myTeal!70!black] at (4.13,-1.34) {Corank at most one};
  \node[detail] at (4.13,-1.76) {At least $2^r$ branches under \eqref{eq:corank}};
  \draw[link] (mean.south -| basecount.north) -- (basecount.north);
  \draw[link] (mean.south -| more.north) -- (more.north);
  \node[wide] (both) at (0,-3.10) {};
  \node[head] at (0,-2.89) {Joint selection of the means and spectral shifts};
  \node[detail] at (0,-3.31) {Lemma~\ref{lem:SF} separates the formal branches at finite orders on each compact piece.};
  \draw[link] (basecount.south) -- (basecount.south |- both.north);
  \draw[link] (more.south) -- (more.south |- both.north);
  \node[half] (aux) at (-4.13,-4.65) {};
  \node[head] at (-4.13,-4.44) {Auxiliary frequencies};
  \node[detail] at (-4.13,-4.86) {Extension of the identities by Lemma~\ref{lem:FR}};
  \node[half] (kam) at (4.13,-4.65) {};
  \node[head] at (4.13,-4.44) {Analytic fixed point};
  \node[detail] at (4.13,-4.86) {One multiplier in \eqref{eq:PH5} for both equations};
  \draw[link] (both.south -| aux.north) -- (aux.north);
  \draw[link] (both.south -| kam.north) -- (kam.north);
  \node[wide,draw=blue!50!black,fill=blue!4] (sector) at (0,-6.20) {};
  \node[head,text=blue!47!black] at (0,-5.99) {Vanishing of the residual at real parameters};
\node[detail] at (0,-6.41) {Holomorphic approximation in \eqref{eq:dbar} and boundary uniqueness in Lemma~\ref{lem:RE}.};
  \draw[link] (aux.south) -- (aux.south |- sector.north);
  \draw[link] (kam.south) -- (kam.south |- sector.north);
  \node[half] (tori) at (-4.13,-7.75) {};
  \node[head] at (-4.13,-7.54) {Geometrically distinct tori};
  \node[detail] at (-4.13,-7.96) {The means distinguish the images.};
  \node[half] (rates) at (4.13,-7.75) {};
  \node[head] at (4.13,-7.54) {Exceptional sets};
  \node[detail] at (4.13,-7.96) {Both sections satisfy \eqref{eq:pure} for $m\geqslant2$.};
  \draw[link] (sector.south -| tori.north) -- (tori.north);
  \draw[link] (sector.south -| rates.north) -- (rates.north);
\end{tikzpicture}
\caption{Proof of Theorems~\ref{thm:main}--\ref{thm:corank}. For $m=1$ or in the absence of nonzero shifts, the residual vanishes on a disc and no auxiliary frequencies are needed.}
\label{fig:main}
\end{figure}

We work under the hypotheses of Theorem~\ref{thm:weak}.
Indeed, under \eqref{eq:twist} the critical point $z_*=I_*(\omega)$ is isolated and the local degree of $\nabla f_\omega$ equals $\operatorname{sgn}\det h_{II}(z_*)$.
Moreover, on the zero level of $f_\omega$ near $z_*$, Taylor's formula yields
\[
 (z-z_*)\cdot\nabla f_\omega(z)=\mathcal{O}(|z-z_*|^3),\quad
 |\nabla f_\omega(z)|\geqslant c|z-z_*| .
\]
Hence this level is transverse to each sufficiently small sphere centered at $z_*$ whenever they meet.
The degree criterion proved in Theorem~\ref{thm:FC} below then implies \eqref{eq:AC0}.
As shown in Figure~\ref{fig:main}, the two bounds require different arguments only for the count of formal branches in Section~\ref{sec:hourcount}.

\newcommand{\stephead}[1]{\par\addvspace{1.1ex}\noindent\textit{#1.}\enspace\ignorespaces}

\subsubsection{The embedding and its linearized equation}\label{sec:ka}

Fix $\omega\in\mathcal D(\gamma,\kappa)$ as in Theorem~\ref{thm:weak}, put $z_*=I_*(\omega)$ and $\bar\omega=(\omega,0)$. For $m=1$ use the same definitions with $\kappa>0$. At independent means $\xi=(b,z)$ near $\T^r\times\{z_*\}$ write
\[
 K=(Q,I)=(\theta,b,z)+w,\quad Y=\Id_{2n}+Z,\quad
 \av{w}=\av{Z}=0 .
\]
Here $w$ denotes the full displacement from the prescribed means. The columns of $Y$ will reduce the linearized equation to constant coefficients. Put $X=X_{H_\e}$, $\mathcal A=DX(K)$ and
\begin{equation}\label{eq:KA7}
 E_K=X(K)-D_\omega K+c,\quad E_Y=\mathcal A Y-D_\omega Y-YN,\quad
 c=(\bar\omega,0)-\av{X(K)},\quad N=\av{\mathcal A Y}.
\end{equation}
Thus both errors have zero mean. We first solve $E_K=E_Y=0$ formally in $\e$ with $(w,Z)$ of positive order. At each order we determine the coefficient of $w$ before that of $Z$. The respective operators on the nonzero modes are
\begin{equation}\label{eq:KA3}
 N_0-D_\omega,\qquad \operatorname{ad}_{N_0}-D_\omega,\qquad
 N_0=\begin{pmatrix}0&h_{II}(z)\\0&0\end{pmatrix},
 \quad \operatorname{ad}_N(Z)=NZ-ZN .
\end{equation}
Indeed the dependence of $E_Y$ on the new coefficient of $w$ is already known. Since $N_0^2=0$ and $\operatorname{ad}_{N_0}^3=0$, the solution is unique, and any fixed loss of strip width absorbs the finitely many unshifted divisions at each order. The coefficients are analytic on a common chart of the means.

\stephead{The action}
Put $c=(a,\rho)$ and $W=\av{H_\e(K)-I\cdot D_\omega Q}-h(z_*)+\bar\omega\cdot z_*$. At $E_K=0$, integration by parts yields
\[
 \delta W=\av{\rho\cdot\delta Q-a\cdot\delta I}.
\]
For $\delta K=\partial_{\theta_j}K$ the left side vanishes by translation invariance, so $\rho=(0,-\lambda)$. Consequently
\begin{equation}\label{eq:KA8}
 d_\xi W=-\lambda\cdot db-a\cdot dz,\qquad
 W=f_\omega(z)+\e V(b,z)+\mathcal O(\e^2),\quad V(b,z)=\av{P(\theta,b,z,0)} .
\end{equation}
The first-order displacement contributes zero by its vanishing mean. Periodicity in $b$ follows from uniqueness of the recursion. The formal critical branches of $W$ are precisely the branches with $c=0$.

\stephead{The formal spectrum}
Write $\mathbb J=\left(\begin{smallmatrix}0&\Id_n\\-\Id_n&0\end{smallmatrix}\right)$ and extend $V$ independently of the fast angles. Since $\av{w}=\av{Z}=0$, the formal value of $N$ satisfies
\begin{equation}\label{eq:Gamma}
 N^{\rm f}=N_0+\e\mathbb J D^2 V+\mathcal O(\e^2).
\end{equation}
Suppress the superscript for the moment. For $L=Y^{-1}\partial_\theta K$ and $S=Y^\top\mathbb JY$, differentiation of \eqref{eq:KA7} yields
\[
 D_\omega L=NL,\qquad D_\omega S=-N^\top S-SN .
\]
Both are constant in $\theta$ since the operators on the right at $\e=0$ are nilpotent. Thus $S=\mathbb J+\mathcal O(\e^2)$ is invertible and $N$ is similar to $-N^\top$. Taking means in $YL=\partial_\theta K$ identifies $L$ with the inclusion of the fast angles, and $NL=0$. Also $L^\top SL=0$ since the pullback of the symplectic form is exact and its coefficients are constant.

Since $L^\top SN=-(NL)^\top S=0$, the induced maps of $N$ on $\operatorname{im} L$ and on the quotient by $\ker(L^\top S)$ vanish. Hence all nonzero eigenvalues come from the induced matrix $N_s$ on $\ker(L^\top S)/\operatorname{im} L$, skew with respect to the induced nondegenerate alternating form. In particular $\det(t\Id_{2n}-N)=t^{2m}\det(t\Id_{2r}-N_s)$. Represent each class by setting the fast angles to zero and solving $L^\top S v=0$ for the fast actions. These actions are $\mathcal O(\e^2)$ times the slow coordinates. Thus in the order of slow actions followed by slow angles, $N_s$ equals the corresponding block of \eqref{eq:Gamma} modulo $\mathcal O(\e^2)$.

\subsubsection{Real Puiseux series and approximate zeros}\label{sec:signs}

As shown by Gallavotti--Gentile--Giuliani~\cite{GGG06}, fractional powers of $\e$ can occur even at a simple resonance with a degenerate critical point of finite order. See also Corsi--Gentile~\cite{CG08} for subharmonic bifurcations. Here we need to pass from critical points of truncations of $W$ to formal branches while preserving inequalities between critical values.

Put $\mathcal A_d=\R\{x_1,\ldots,x_d\}[[t]]$, where the coefficients are real analytic germs at zero whose domains may depend on the order. Order the real Puiseux field $\mathbb P=\bigcup_{q\geqslant1}\R((t^{1/q}))$ by the leading coefficient. For a Puiseux series $F$ write $[t^a]F$ for the coefficient of $t^a$ and $\ord_t F$ for the least exponent with nonzero coefficient, with $\ord_t 0=+\infty$. We call $F$ small if $\ord_t F>0$.
Along $t_j\to0^+$, $x_j\to0$, call a sequence flat if it is $\mathcal{O}(t_j^N)$ for every $N$. Evaluate $F\in\mathcal A_d$ modulo flat sequences by requiring agreement with every truncation through order $N$ up to $\mathcal{O}(t_j^{N+1})$. Indeed, sum through the largest $l\leqslant j$ for which all coefficients through $l$ are defined at $x_j$ and bounded by $t_j^{-1}$. Then $l\to+\infty$ and the coefficient of order $N+1$ stays bounded. Evaluation thus respects sums and products.

\begin{lemma}\label{lem:formal-lift}
Suppose that each of finitely many functions $F_i\in\mathcal A_d$ is nonnegative up to a flat error along the same sequence as above.
Then there exists a small $x(t)\in\mathbb P^d$ with $F_i(t,x(t))\geqslant0$ for all $i$.
For jointly analytic inputs the series can be chosen convergent.
\end{lemma}

\begin{proof}
By the Newton--Puiseux theorem in characteristic zero (see Basu--Pollack--Roy~\cite[Theorems~2.113 and~2.114]{BPR06} and Kedlaya~\cite{Ked98}), the field $\mathbb P$ is real closed and $\mathbb P(\mathrm i)$ is algebraically closed. The same holds for convergent series with the same ordering. Indeed, after clearing fractional powers, the square-free part of a monic polynomial over the complex meromorphic germs has simple roots on a punctured disc. The monodromy permutes finitely many roots, so a further power substitution makes them single-valued. The polynomial root bound then implies that each has at most a pole at zero. Thus adjoining $\mathrm i$ also yields an algebraically closed field in the convergent case.

We induct on $d$, the case $d=0$ following from the leading terms. Discard zero series, divide out initial powers of $t$ and omit units, which must be positive. If none remain, take $x=0$. Write $x=(x',y)$ after choosing the last axis outside the zero sets of the initial homogeneous parts of the remaining germs at $t=0$. Up to positive units the inequalities become
\[
 P_i(y;a)=\epsilon_i y^{n_i}+\sum_{l=0}^{n_i-1}a_{il}(t,x')y^l\geqslant0,\quad
 \epsilon_i=\pm1,\quad a_{il}\in\mathcal A_{d-1},\quad a_{il}(0,0)=0 .
\]
Indeed, for a germ $F$ of order $n$ on this axis, divide $y^n$ by $F$ successively in powers of $t$, using analytic Weierstrass division~\cite{Dem12} by $F(0,x',y)$ at each order. More explicitly, in $y^n=UF+R$ we obtain $U_j=[t^j]U$ and $R_j=[t^j]R$ as the quotient and remainder on dividing
$[t^j](y^n-\sum_{0\leqslant l<j}t^l U_l F)$ by $F(0,x',y)$, with $\deg_y R_j<n$. The quotient $U$ is a unit and $R(0,0,y)=0$. The stated form follows from the sign of $U$. For jointly analytic inputs include $t$ among the base variables. All these operations preserve inequalities up to flat errors.

For independent real coefficients $a=(a_{il})$ consider the condition
\[
 \exists\,y\in[-1,1]\quad P_i(y;a)\geqslant0\ \text{for all }i,\quad
 y\prod_i P_i(y;a)=0 .
\]
Whenever the inequalities are feasible on $[-1,1]$, a solution of least absolute value satisfies the last equality, since otherwise it could be moved toward zero. The coefficient set is closed by compactness and semialgebraic by projection~\cite[Theorem~2.92]{BPR06}. By the finiteness theorem of Bochnak--Coste--Roy~\cite[Theorem~2.7.2]{BCR98}, the condition is equivalent to a finite disjunction of systems of weak polynomial inequalities in $a$. Its universal closure is a first-order statement with real coefficients, so the equivalence transfers to either Puiseux field by the transfer principle~\cite[Theorem~2.98]{BPR06}.

At $(t_j,x'_j)$ increase each sampled constant coefficient by $\max\{0,-P_i(y_j;a)\}$, a flat quantity. Since $|y_j|\leqslant1$ eventually, the modified vectors satisfy one fixed system along a subsequence. The unmodified vectors are bounded, so they satisfy that system up to flat errors. Induction applied to its polynomials in $a(t,x')$ yields a small $x'(t)$ satisfying it exactly. The transferred condition supplies $y$ in the same field. It is small since it is zero or a root of a polynomial with leading coefficient $\pm1$ and small lower coefficients.
\end{proof}

\subsubsection{The number of formal critical branches}\label{sec:hourcount}

Fix $\omega$, write $f=f_\omega$ and consider, as in \eqref{eq:KA8},
$W=f(z)+\sum_{k\geqslant1}\e^kW_k(b,z)$ with real analytic coefficients near $\T^r\times\{z_*\}$.
A real formal branch has entries in $\R[[\e^{1/q}]]$ for some positive integer $q$. For a branch $\xi(\e)=(b(\e),z(\e))$ solving $W_\xi=0$, we call $W(\e,\xi(\e))$ its formal critical value.
We compare branches using a common denominator and the same local lift at coincident constant angles.
Put $V_0=W_1(\cdot,z_*)$ and take cohomology over $\R$.

\begin{theorem}\label{thm:FC}
Under the isolation and boundary hypotheses on $D$ and \eqref{eq:AC0}, $W_\xi=0$ has at least $r+1$ distinct real formal branches with $z(0)=z_*$. Either infinitely many constant terms occur or at least $r+1$ formal critical values are distinct. Nonzero local degree of $\nabla f$ at $z_*$ suffices for \eqref{eq:AC0}.
\end{theorem}

\begin{proof}
Sard's theorem~\cite{Sar42} applied to $|z-z_*|^2$ on the punctured zero level of $f$ permits the choice of $D$ in Section~1.2.
In a boundary collar put $P=\Id-\chi_0 nn^\top$, with $n$ the outward radial unit vector and $0\leqslant\chi_0\leqslant1$ a smooth cutoff supported there, equal to one precisely on $\partial D$. Use the identity elsewhere and on angle vectors. Then $P\nabla g$ is tangent to the boundary for every smooth $g$.

\stephead{The degree criterion}
For $s>0$ the flow $\phi_s$ of $-P\nabla f$ pushes $K_\pm=\{f\leqslant\pm\delta\}\cap D$ into $D_\pm$ by transversality. Thus $D_\pm\hookrightarrow K_\pm$ are homotopy equivalences. On these compact manifolds with corners the time maps are homotopic to the identity. By strict descent off equilibria their fixed sets coincide in the common invariant open set $D_-$, with $z_*$ the only additional fixed point in $K_+$. Writing $\chi$ for the Euler characteristic, we obtain from the Lefschetz formula, locality and additivity of the fixed point index~\cite{Dold}
\begin{equation}\label{eq:RFC1}
 \sum_j(-1)^j\dim H^j(D_+,D_-)=\chi(K_+)-\chi(K_-)
 =\operatorname{ind}(\phi_s,z_*)=\deg_{z_*}\nabla f .
\end{equation}
The last equality for small $s>0$ follows from $(\Id-\phi_s)/s\to\nabla f$ uniformly on a small sphere about $z_*$.

\stephead{The descent flow at equally spaced times}
Put $\Crit(V_0)=\{b\in\T^r:(V_0)_b(b)=0\}$. The proof will only require the smooth coefficients to be analytic near $\Crit(V_0)\times\{z_*\}$, since the leading angular equation is $(V_0)_b=0$. We shall use this observation for the one-dimensional reductions below.
Extend them smoothly to $\T^r\times D$ by cutoffs equal to one near the central torus.
Choose a decreasing sequence $t=t_j\to0^+$ with $t\max_{1\leqslant k\leqslant j}\|W_k\|_{C^1}\leqslant1$ and set $g=f+\sum_{k=1}^jt^kW_k$.
Separating the first omitted term bounds the remainder after any fixed order $p$ by $\mathcal{O}(t^{p+1})$ in $C^1$.
The flow $\Phi_s$ of $-P\nabla g$ preserves $Y=\T^r\times D_+$ and $B_-=\T^r\times D_-$ since $\langle\nabla f,P\nabla g\rangle>0$ at $f=\pm\delta$ for large $j$.

We use the product of the $r$ angular classes as in the cup-length estimate~\cite{Rob02}. Suppose only finitely many constant terms occur. Choose $\beta\in\T^r$ with each $\beta_i$ avoiding their $i$th angular coordinates.
For every $T>0$ some trajectory in $Y$ stays outside $B_-$ through time $(r+1)T$ and satisfies $b_i(iT)=\beta_i$ for $1\leqslant i\leqslant r$.
Indeed, with the coordinate projections $\pi_i,\pi_z$, the map
\[
 \Psi=(\pi_1\Phi_T,\ldots,\pi_r\Phi_{rT},\pi_z\Phi_{(r+1)T})
\]
is homotopic to the identity on $(Y,B_-)$ by scaling all times together.
If there were no such trajectory, forward invariance of $B_-$ would imply $\Psi(Y)\subset R$, where $R=B_-\cup((\T^r\setminus\{\beta\})\times D_+)$.
The relative cross product of the local orientation class at $\beta$ with a nonzero class in \eqref{eq:AC0} belongs to $H^*(Y,R)$ since the two sets are open~\cite{Hat02}.
Its image in $H^*(Y,B_-)$ pairs nontrivially with the torus fundamental class times a relative cycle detecting the latter class, whereas factorization through $(R,B_-)$ would make its pullback zero.

Write $\xi(s)$ for this trajectory. Since $0\leqslant P\leqslant\Id$, along it we have
\[
 |\dot\xi(s)|^2\leqslant E(\xi(s)):=\langle\nabla g,P\nabla g\rangle(\xi(s))
       =-\frac{d}{ds}g(\xi(s)).
\]
Take $T=\exp(1/t)$. In the middle third of each interval $[iT,(i+1)T]$, $0\leqslant i\leqslant r$, choose a point $\xi_i$ with $E\leqslant C/T$, possible since the total drop is bounded.
Along any sequence in this band $|f|\leqslant\delta$ with flat $E$, every limit point has $z=z_*$ by transversality and isolation. Hence $P=\Id$ eventually, $\nabla g$ is flat and $t^{-1}g_b\to0$, so the limiting angle is critical for $V_0$.

For some integer $A>0$ all successive drops $g(\xi_{i-1})-g(\xi_i)$ exceed $t^A$ for large $j$.
Otherwise for arbitrarily large integers $p$ some drop is at most $t^p$ at arbitrarily large indices. Passing to a subsequence fixes the index $i$ of this drop and makes it flat. For large $j$ the unit interval $[iT,iT+1]$ lies between the two observations. Hence
\[
 \left(\int_{iT}^{iT+1}|\dot\xi(s)|\,ds\right)^2
 \leqslant\int_{iT}^{iT+1}E(\xi(s))\,ds
 \leqslant g(\xi_{i-1})-g(\xi_i).
\]
Thus both the distance traveled on this interval and the integral of $E$ are flat.
Choose a point of this unit interval at which $E$ does not exceed its average there. Passing to a limit and applying Lemma~\ref{lem:formal-lift} to $W_\xi=0$, we obtain a formal branch whose $i$th angle has constant term $\beta_i$, a contradiction.
We now take a convergent subsequence of the tuples and use local coordinates at their limits. Lemma~\ref{lem:formal-lift} applies simultaneously to
\[
 W_\xi(t,\xi_i)=0,\quad 0\leqslant i\leqslant r,\quad
 W(t,\xi_{i-1})-W(t,\xi_i)\geqslant t^A,\quad 1\leqslant i\leqslant r ,
\]
where an equality is imposed by both signs.
The inequalities separate the resulting $r+1$ formal values. If infinitely many constant terms occur, the branch count is immediate.
\end{proof}

\stephead{The count under the corank condition}
For $r=1$ Theorem~\ref{thm:FC} already suffices. For $r\geqslant2$ under \eqref{eq:corank} use local angular coordinates $(x,s)$ at each critical point of $V_0$, with $(V_0)_{xx}$ invertible of size $r-1$.
Solving $(V_0)_x=0$ for $x=X_0(s)$ reduces criticality to $v'(s)=0$ for $v(s)=V_0(X_0(s),s)$.
Indeed $v'(s)=(V_0)_s(X_0(s),s)$ is either identically zero or has an isolated zero. In the former case differentiation of the critical equations shows that the tangent to the arc spans the Hessian kernel. By compactness, the critical set consists of finitely many isolated points and finitely many embedded circles.
Write $L$ for the number of circles and $N$ for the number of isolated points where $v'$ changes sign.

Near an isolated point an analytic change of $s$ reduces $v-v(0)$ to $cs^d$, $c\ne0$, $d\geqslant2$, by extracting the $d$th root of a positive unit.
Add $\lambda cs$ to $V_0$ for odd $d$ and $\lambda cs^2$ for even $d$, with $\lambda>0$ small. The reduced derivatives are $c(ds^{d-1}+\lambda)$ and $cs(ds^{d-2}+2\lambda)$, respectively. The former has no zero and the latter has one simple zero, corresponding to a nondegenerate critical point by the Schur complement.
On each circle use normalized arc length $s\in\T$ and normal fiber coordinates $x$ in an analytic tube. Adding $\lambda\cos s$ leaves the normal equation unchanged, with unique solution $x=0$ by normal invertibility, and produces two nondegenerate critical points.
Localize the additions by disjoint cutoffs equal to one near each component. On their transition regions $|\nabla V_0|$ is bounded below, so the Morse inequalities~\cite{Mil63} yield $N+2L\geqslant2^r$.

For the original $W$ solve $\e^{-1}W_x=0$ for $x=X(\e,s,z)$ by the implicit function theorem at order zero and inversion of $(W_1)_{xx}$ on that initial graph at each successive order.
Here $X(0,s,z_*)=X_0(s)$.
The reduced action $G=W(\e,X,s,z)$ satisfies $G_s=W_s$, $G_z=W_z$ on the graph, with $G_0=f$ and $G_1(s,z_*)=v(s)$.
On a critical circle the local normal solutions agree on overlaps by uniqueness. We may therefore apply Theorem~\ref{thm:FC} with one angle to obtain two distinct branches.

It remains to treat the $N$ isolated extrema of the reduced functions. At each such point $d$ is even. In the coordinate where $v(s)-v(0)=cs^d$, substitute $2\sin(s/2)$ for $s$ throughout $G$. This local change of variable has derivative one at zero. Keeping the same notation, we obtain a function $v(s)=v(0)+c(2-2\cos s)^{d/2}$ which extends to the circle with just one further critical point, at $\pi$.
Extend $G$ coefficientwise by $f+\e v+\chi(G-f-\e v)$, using a smooth cutoff $\chi$ at each order, supported in the coordinate chart and equal to one near $(0,z_*)$.
The first coefficient at $z_*$ remains $v$, and all coefficients are analytic near both possible constant terms.
Since only two constant terms are possible, the proof of Theorem~\ref{thm:FC} yields two distinct formal critical values.
Near $\pi$ the action is $f+\e v$, so $s=\pi$ since $v'$ has a simple zero there. For any corresponding branch $z(\tau)$, with $\e=\tau^q$, we have
\[
 \frac{d}{d\tau}f(z(\tau))=\nabla f(z(\tau))\cdot z'(\tau)=0,\quad f(z(0))=0 .
\]
Thus all branches at the added extremum contribute only the value $\e v(\pi)$.
One branch must therefore start at zero.
Lifting by $X$ preserves distinctness by projection, proving the $2^r$ bound.

\subsubsection{Selection of the means and the spectral shifts}\label{sec:flag-select}

By Section~\ref{sec:hourcount} we can choose $N_*$ formal critical branches with distinct joint means, where $N_*=r+1$ for Theorems~\ref{thm:main}--\ref{thm:weak} and $N_*=2^r$ for Theorem~\ref{thm:corank}.
In the latter case we discard the null set where \eqref{eq:corank} fails. This set is measurable since the actions admitting a critical point of corank at least two form a relatively closed set by compactness of $\T^r$.
For the two equations in \eqref{eq:KA7} we use the single operator
\[
 \mathcal L_N=\diag(N,\operatorname{ad}_N),\quad
 d_0=2n+(2n)^2,\quad \chi_N(t)=\det(t\Id_{d_0}+\mathcal L_N).
\]
On mode $k\ne0$ write $\ell_k=-\mathrm i k\cdot\omega$ and $A_k=\ell_k\Id_{d_0}+\mathcal L_N$.
On the formal solution, the eigenvalues $\mu_i$ of $\mathrm iN^{\rm f}$ include zero and are symmetric about zero. Triangularization shows that the eigenvalues of $-\mathrm i\mathcal L_{N^{\rm f}}$ are the differences $\mu_i-\mu_j$ as a set, including in the presence of Jordan blocks.

On each critical branch split $\chi_{N^{\rm f}}$ by the Newton--Puiseux theorem~\cite[Theorem~2.114]{BPR06} and choose a common denominator $Q$ for all branches and roots, writing $\e=\tau^Q$.
All roots have zero constant term by nilpotence.
Keep the factor $\zeta^{h_0}$ corresponding to the identically zero roots.
For the distinct nonzero roots introduce real coordinates $\sigma$, one for each real root and two for each conjugate pair $u\pm\mathrm i v$. Write $\zeta_j(\sigma)$ for these linear forms, $h_j$ for the corresponding multiplicities and put
\[
 \Psi_\sigma(\zeta)=\zeta^{h_0}\prod_j(\zeta-\zeta_j(\sigma))^{h_j},\quad
 \Delta_j(\sigma)=\mathrm i\zeta_j(\sigma).
\]
Thus $\ell_k-\zeta_j=-\mathrm i(k\cdot\omega-\Delta_j)$. In a neighborhood of the real parameter values we use the complex-linear extensions of these forms.

\stephead{An auxiliary equation}
We adapt the fixed point argument of Alazard--Shao~\cite[Section~4]{AS26} and their matrix reduction~\cite[Section~5]{AS25}. Here the constant matrix is unknown and we must retain its spectral shifts. We include the Fourier estimates since we need analytic solutions and uniform bounds as the divisor thresholds decrease.

Write $\Pi f=f-\av{f}$ and define the paraproduct
\[
 T_a f=\sum_{|l|_1<|k|_1/4}a_l f_k e^{\mathrm i(l+k)\cdot\theta}.
\]
It acts on zero-mean functions, with $T_{\Id}=\Id$. Here $a_l,f_k$ are Fourier coefficients. A matrix acts by left multiplication on each member of a pair. Set
\[
 U=(w,Z),\quad V_*=T_Y^{-1}U,\quad C[h]=D^2X(K)[h,\cdot]Y,
 \qquad \mathcal B=T_{\mathcal A}T_Y-T_{\mathcal A Y}.
\]
Here $T_Y^{-1}$ is the operator inverse, defined by the Neumann series for $\Id+T_Z$. Define the remainder by
\[
 R=\Pi(X(K),\mathcal A Y)-T_{\mathcal A}U-(0,T_Cw)+\mathcal B V_* .
\]
Since $[D_\omega,T_Y]=T_{D_\omega Y}$ and $T_Y\mathcal L_N V_*=T_{YN}V_*-(0,ZN)$, substitution in \eqref{eq:KA7} yields
\begin{equation}\label{eq:para-id}
 (E_K,E_Y)=T_Y(\mathcal L_N-D_\omega)V_*+T_{E_Y}V_*+(0,T_Cw)+R .
\end{equation}
For a block diagonal multiplier $\mathscr I$ on nonzero modes, extended by zero on constants, define $U'=(w',Z')$ by
\begin{equation}\label{eq:fp}
 U'=-T_Y\mathscr I T_Y^{-1}\big(R+(0,T_Cw')\big).
\end{equation}
All coefficients, including $N$, are evaluated at $U$. The first row determines $w'$ before the second is used. If $\mathscr I_k=A_k^{-1}$, at a fixed point \eqref{eq:para-id} reduces to $(E_K,E_Y)=T_{E_Y}V_*$. This forces $E_Y=0$ and hence $E_K=0$, formally by positive order, or analytically by $\|T_{E_Y}V_*\|_{\ell^1}\leqslant\|E_Y\|_{\ell^1}\|V_*\|_{\ell^1}$ when $\|V_*\|_{\ell^1}<1$. Here $\ell^1$ refers to Fourier coefficients, and differentiation in $\theta$ is allowed on a smaller strip.

\stephead{The joint equations}
Write $\widehat\eta=(\widehat\xi,\widehat\sigma)$ for a branch with its root coordinates and $z_0=\widehat z(0)$. Treat $\eta=(\xi,\sigma)$ as independent and use the formal multiplier
$\mathscr I_k^{\rm f}=\operatorname{adj} A_k/\Psi_\sigma(\ell_k)$
expanded at $\sigma=0$. At $\e=U=0$, $R$ and $D_U R$ vanish since the coefficients of the linear terms are constant. Thus \eqref{eq:fp} has a unique formal fixed point in $(\e,\sigma)$, divisible by $\e$, since its right-hand side has zero derivative in $U$ at the origin. For its values $c^\sharp,N^\sharp$ put
\begin{equation}\label{eq:full}
 \mathcal F^{\rm f}(\eta)=\big(c^\sharp,\chi_{N^\sharp}-\Psi_\sigma\big),
\end{equation}
where the last entry denotes the coefficient vector.
On each critical branch with its chosen roots the solution of \eqref{eq:KA7} with zero errors satisfies \eqref{eq:fp} by \eqref{eq:para-id}, so \eqref{eq:full} vanishes. Conversely any formal zero with $\widehat\sigma(0)=0$ makes the multipliers exact and recovers the same formal equations. All derivatives in $\eta$ have nonnegative $\tau$ orders there. Indeed $\Psi_0(\ell_k)=\ell_k^{d_0}\ne0$ and each fixed coefficient uses only finitely many unshifted divisions on successively smaller strips.

\begin{lemma}\label{lem:SF}
Up to a null set each $\mathcal D(\gamma,\kappa)$ is covered by countably many compact pieces of positive measure. On each piece there are $N_*$ formal solutions $\widehat\eta$ of \eqref{eq:full} with pairwise distinct joint means, $\widehat z(0)=I_*(\omega)$ and $\widehat\sigma(0)=0$. The denominator $Q$, the multiplicities and the orders of the nonzero shifts and of the determinants in \eqref{eq:SF1} are fixed on the piece. So are the orders separating the joint means of different branches and the distinct roots on each branch. Each solution satisfies a square system
\begin{equation}\label{eq:SF1}
 \mathcal H^{\rm f}(\widehat\eta)=0,\quad
 \nu=\ord_\tau \det D_\eta\mathcal H^{\rm f}(\widehat\eta)<+\infty.
\end{equation}
Its rows are differential polynomials in \eqref{eq:full} and equations prescribing coordinates by polynomials in $\tau$. All fixed-order coefficients are Lipschitz on the piece. The leading coefficients of the determinants in \eqref{eq:SF1}, the nonzero shifts and the differences separating the means and roots are bounded away from zero in modulus. For each shift the imaginary part of its leading coefficient either vanishes throughout the piece or has modulus bounded below.
\end{lemma}

\begin{proof}
\stephead{Free coordinates}
Start with the solutions just obtained at one fixed frequency. The following argument works for real analytic germs at a point or for formal germs in the increments of the variables over $\R((\tau))$. In the latter application the original rows and their derivatives at the solution have nonnegative orders.

Take the family generated by the original equations under polynomial operations with rational coefficients and partial differentiation. Among its members vanishing at the point choose a list $G$ whose differentials are independent and span the differentials of all such members. Write the variables as $(u,y)$ so $D=\det G_u\ne0$ there, with $D=1$ for the empty list. For each free coordinate $y_i$ and every member $H$ vanishing at that point,
\[
 V_iH=D\partial_{y_i}H-
    ((\operatorname{adj}G_u)G_{y_i})\cdot\partial_u H
\]
is another such member. Indeed $V_iG=0$, and $dH$ is in the span of the selected rows there. The same holds for every iterated derivative by the $V_i$. If there are no selected rows take $V_i=\partial_{y_i}$. If there are no free coordinates the next step is unnecessary.

On the implicit graph $G=0$ through the point, differentiation in the free variable $y_i$ is restriction of $D^{-1}V_i$.
By the product rule all derivatives of the restriction of $H$ therefore vanish at the point.
In the analytic case $H$ vanishes on the connected local graph.
For countably many equations on a common domain the identity theorem applies to each on this same graph.

In the formal case the same argument first establishes the identity on the formal implicit graph over $\R((\tau))$.
To substitute polynomials for the free coordinates, let $A=G_u$ and $B=G_y$ at the original solution $(\widehat u,\widehat y)$ and put $\nu_0=\ord_\tau\det A$.
In all cases choose an integer $d\geqslant0$ large enough to include the leading terms of all nonzero shifts and the first differences of all distinct means and roots.
For an integer $N>\nu_0+d$ set $u=\widehat u+\tau^N U$, $y=\widehat y+\tau^{N+\nu_0}Y$.
Taylor expansion yields
\[
 \tau^{-N}A^{-1}G(u,y)
 =U+\tau^{\nu_0}A^{-1}BY+\tau^{N-\nu_0}R(U,Y),
\]
where $R$ has order at least two in $(U,Y)$ and coefficients in $\R[[\tau]]$ since $\tau^{\nu_0}A^{-1}$ has entries in this ring.
Solving degree by degree in $Y$, we obtain $U(Y)$ over $\R[[\tau]]$ with $U(0)=0$.
By uniqueness it describes the same graph after rescaling.
Truncating $\widehat y$ through order $N+\nu_0$ makes $Y$ divisible by $\tau$, so the substitution is well defined.
All the original rows still vanish, and the coefficients through order $d$ and the leading determinant are unchanged.
The prescribed coordinate equations together with $G$ form \eqref{eq:SF1}.

\stephead{Finitely many coefficients}
Write $\widehat\eta=\sum_{j\geqslant0}\eta_j\tau^j$ and denote truncation through degree $j$ by $[\cdot]_{\leqslant j}$. Choose $L_0>\max\{d,\nu\}$ and put $P_j=[\widehat\eta]_{\leqslant j}$,
$C_j=D_\eta\mathcal H^{\rm f}(P_j)$,
$c=[\tau^\nu]\det C_{L_0}\ne0$. For $j>L_0$,
\[
 \eta_j=-c^{-1}[\tau^{j+\nu}](\operatorname{adj} C_{j-1})\mathcal H^{\rm f}(P_{j-1}).
\]
This follows by Taylor expansion since $2j>j+\nu$.
Consequently the coefficients of $P_{L_0}$ and of the prescribed polynomials for all branches form a finite real vector $a$ determining the series.
In forming $a$ we omit the zero constant terms of $\sigma$ from both the truncations and any prescribed coordinate polynomials.
On the open set where $c\ne0$ the recursion defines the higher coefficients analytically in $a$, even off the solution set. The lower coefficients of the determinant are required to vanish separately.
Impose all coefficients of \eqref{eq:full} and \eqref{eq:SF1}, the prescribed orders, the vanishing of the leading imaginary parts of the shifts whenever required, and the equality of the constant actions $z_0$ together with $h_I(z_0)=\bar\omega$.
These are countably many real analytic equations in $a$ and finitely many open conditions on a common domain.
Indeed, a term $\partial_\sigma^\alpha(\e^l\sigma^\beta)$ can contribute at order $p$ only if $\beta\geqslant\alpha$ componentwise and $Ql+|\beta|-|\alpha|\leqslant p$.
Thus, apart from division by the fixed leading determinants, the expansion at $\sigma=0$ requires only finitely many applications of the unshifted inverse operators at each order.
All Fourier modes are retained in these operations. Fix two positive strip widths below the initial width and divide their difference among the finitely many operations needed for a given coefficient. Only the fast angles incur this loss, so the parameter domain need not shrink with the order.

Apply the analytic version of the free-coordinate argument to this list. Prescribe the free coordinates by nearby rationals. This preserves every equation and the open conditions. The constant action cannot move since it remains in a ball where $z_*$ is isolated. The resulting systems $U(\omega,a)=0$, $\det U_a\ne0$, form a countable list, using countably many coordinate boxes and only the operations above.

Fix $\gamma_*\in(0,1)$ so small that
$\gamma_*\exp(-\langle k\rangle^{1/8})\leqslant\frac{1}{2}\gamma\langle k\rangle^{-\kappa}$ for $k\ne0$.
For the construction of a chart about a regular solution $(\omega_0,a_0)$ we allow complex $\Omega$ in a ball of radius $\rho$ about $\omega_0$ with
\[
 |k\cdot\Omega|\geqslant 2^{-1/2}\gamma_*\exp(-\langle k\rangle^{1/8}),\quad k\ne0 .
\]
The operations at any fixed order are locally Lipschitz on this set and holomorphic along holomorphic curves in the set. Indeed, for each integer $b\geqslant1$, subtraction bounds the difference quotients of $(k\cdot\Omega)^{-b}$ by $C_b\langle k\rangle\exp(C_b\langle k\rangle^{1/8})$, absorbed by any fixed positive loss of width. Finite Fourier approximation then justifies the holomorphic operations. Real and imaginary parts of coefficients are taken before complexification, using reflected analytic functions.

With $B_*=U_a(\omega_0,a_0)^{-1}$ the map $a\mapsto a-B_*U(\Omega,a)$ is a uniform contraction of a small closed complex ball about $a_0$ into itself for $\rho$ small. The fixed point is Lipschitz in $\Omega$, real for real $\Omega$, and holomorphic on the indicated curves. Shrink the ball so that all the finitely many open conditions hold with uniform margins. This keeps unequal constant angles separated on the torus and preserves the lower bounds on the leading coefficients in Lemma~\ref{lem:SF}, including those on the nonzero imaginary parts of the leading coefficients of the shifts. The vanishing of any remaining imaginary parts is imposed below among the identities on the piece.

Use the smaller frequency balls $B_{\rho/20}(\omega_0)$ and the interiors of the parameter balls. Second countability yields a countable subcover for each system. Impose all the identities on each graph over $\mathcal D(\gamma,\kappa)$, then the measurable condition $z_0=I_*(\omega)$. Exhaust the resulting sets, inside the interior of $B$, up to null sets by compact subsets of positive measure. The measurable choice $I_*$ enters only here. The continuation below uses the graph, which does not require isolation or the topological hypothesis at auxiliary frequencies.
\end{proof}

For use with the same charts set
\[
 \mathcal D_*(\gamma_*)=\{\Omega\in B:
 |k\cdot\Omega|\geqslant\gamma_*\exp(-\langle k\rangle^{1/8})
 \text{ for all }0\ne k\in\Z^m\}.
\]

\subsubsection{Extension of the formal identities to nearby frequencies}\label{sec:flag-ray}

The graph just constructed solves the finite system $U=0$.
We have so far imposed the remaining identities only on the selected compact set.
For the approximation of the frequency in Section~\ref{sec:hourflag} we need all these identities on the same neighborhood in $\mathcal D_*(\gamma_*)$.

We use the following boundary uniqueness argument.
Let $D\subset\R$ be a compact set of positive length and let $h>\operatorname{diam}D$. Consider the domain
\[
 \mathcal V(D,h)=\{x+\mathrm i y:\ \dist(x,D)<y<h\}.
\]
A bounded holomorphic function $f$ on this set which extends continuously with value zero to $D$ vanishes identically. Indeed the set is connected since the cones from all points of $D$ overlap near the top.
We may even allow a single isolated point of $D$ at which no boundary value is specified.
Normalize the bound to one and consider
\[
 p(x+\mathrm i y)=\frac1\pi\int_D\frac{y\,ds}{(s-x)^2+y^2}-\frac{1}{2} .
\]
This harmonic function is nonpositive at the top and on the sides.
On the sides the missing interval $(x-y,x+y)$ accounts for half the Poisson integral, and on the top $|D|/(\pi h)<1/2$.
At an isolated point $p$ tends to $-1/2$.
At a density point of $D$ the vertical limit is $1/2$, by convergence of the Poisson integral at Lebesgue points (see Stein--Shakarchi~\cite{SS05}).
For every $M>0$, the subharmonic maximum principle (see Demailly~\cite{Dem12}) applied to $\log|f|+Mp$ yields $\log|f|\leqslant-Mp$ throughout the domain.
Letting $M\to\infty$ proves vanishing on the open set $p>0$ and hence everywhere.

\begin{lemma}\label{lem:FR}
On the pieces of Lemma~\ref{lem:SF} the formal identities extend to all sufficiently close auxiliary frequencies in $\mathcal D_*(\gamma_*)$. The neighborhood is independent of the order. Each fixed coefficient is Lipschitz on the extended chart.
\end{lemma}

\begin{proof}
Take the pieces inside balls $B_{\rho/20}(\omega_0)$ as constructed above. Fix $\omega'$ in $\mathcal D_*(\gamma_*)$ in the same ball. By polar integration about $\omega'$ there are a vector $d\in\R^m$ of length $\rho/8$ and a compact set $T\subset(0,1)$ of positive length for which $\varpi(T)$ lies in the piece, where $\varpi(\lambda)=\omega'+\lambda d$.
Take $D=T\cup\{0\}$ and $\mathcal V=\mathcal V(D,2)$.
For $\lambda=x+\mathrm i y\in\overline{\mathcal V}$ choose $t\in D$ with $|x-t|\leqslant y$. Then $|\lambda|<4$ and for $k\ne0$
\begin{equation}\label{eq:FR2}
 \gamma_*\exp(-\langle k\rangle^{1/8})\leqslant |k\cdot\varpi(t)|
 \leqslant |\Re(k\cdot\varpi(\lambda))|+y|k\cdot d|
 \leqslant\sqrt2\,|k\cdot\varpi(\lambda)| .
\end{equation}
By \eqref{eq:FR2} the whole image belongs to the complex set used for the contraction. Every identity evaluated at $a(\varpi(\lambda))$ is holomorphic in $\mathcal V$, continuous on the closure and zero on $T$. The observation above implies that it vanishes at $\lambda=0$. This works simultaneously for all orders on the same ball.
\end{proof}

\subsubsection{An analytic fixed point}\label{sec:hour-physical}

The series of Lemmas~\ref{lem:SF} and~\ref{lem:FR} may diverge. Gallavotti--Gentile~\cite{GG02} and Gentile--Gallavotti~\cite{GG05} used resummation of Lindstedt series for hyperbolic tori and for elliptic and mixed resonances, respectively. Here we solve \eqref{eq:fp} near the constant terms of each branch, keeping the means and roots independent.

Replace $\omega$ by $\Omega$ on the piece or at the nearby frequencies of Lemma~\ref{lem:FR}. For $K_k=1+|k|_1$, $J\geqslant2$ integral, $0<\alpha<\gamma_*/2$ and $\delta>0$ put
\begin{equation}\label{eq:threshold}
 h_{k,J}=\alpha\exp(-2K_k^{1/8}-2\delta J\mathbf1_{K_k\geqslant J}).
\end{equation}
Let $\vartheta$ be smooth and real, zero on $[0,1/4]$ and one on $[1,+\infty)$. For $p_k=\Psi_\sigma(\ell_k)$ use
\begin{equation}\label{eq:PH5}
 \mathscr I_k=\operatorname{adj} A_k\,
 \frac{\vartheta(|p_k|^2/h_{k,J}^{2d_0})}{p_k},
 \qquad \mathscr I_k=0\quad\text{if }p_k=0 .
\end{equation}
When each factor exceeds $h_{k,J}$ in modulus, as at $\sigma=0$, this agrees locally with the uncut multiplier on that mode. The cutoff is independent of $U$.

\stephead{Three Fourier norms}
For $j=0,1,2$ let $\mathcal X_j$ be the Banach space of Fourier series with finite norm
\[
 \|f\|_j=\sum_{k\in\Z^m}w_j(|k|_1)|f_k|,\qquad
 \lambda_j=(20+j)/50 ,
\]
where
\[
w_j(t)=\exp\{\varrho t+\lambda_j\sqrt t+s\min(t,\lambda_jJ)\},\qquad t\geqslant0 .
\]
Use compatible operator norms for matrices and the sum norm for pairs. We solve for $U$ in the zero-mean subspace of $\mathcal X_0$. Choose $\varrho,s>0$ with $\varrho+s$ strictly below the available strip width. All three weights are submultiplicative. For $0\leqslant p<t/4$ we have
\[
 w_j(t+p)\leqslant w_j(t)w_0(p),\qquad
 \|T_a f\|_j\leqslant\|a\|_0\|f\|_j .
\]
Indeed $\sqrt{t+p}-\sqrt t\leqslant\sqrt p/4$. The capped term has zero increment if $t\geqslant\lambda_jJ$, and otherwise its increment is at most $p<\lambda_jJ/4<\lambda_0J$. Thus on zero-mean series $\|T_Y^{-1}\|_{j\to j}\leqslant(1-\|Z\|_0)^{-1}$ for $\|Z\|_0<1$.

We claim that on a small fixed ball
\begin{equation}\label{eq:rem}
 \|R\|_2\leqslant C(|\e|+\|U\|_0^2),\qquad
 \|D_U R\|_{0\to2}\leqslant C(|\e|+\|U\|_0).
\end{equation}
In a Fourier product let $H$ be the largest input length and $T$ the sum of the others. If $T\geqslant H/8$, the product of the input weights $w_0$ dominates $w_2(H+T)$. If $H\leqslant\lambda_0J$ the capped lengths sum to $H+T$. Otherwise their sum is at least $\lambda_0J+\min(T,\lambda_0J)\geqslant9\lambda_0J/8>\lambda_2J$. The square roots sum to at least $\sqrt H+\sqrt T$ if $T\leqslant H$, and at least $(H+T)/\sqrt H$ otherwise, in both cases at least $1.1\sqrt{H+T}$ for $H>0$.

If $T<H/8$, any partial sum containing the largest frequency has length at least $H-T>7H/8$. Thus the two products in $\mathcal B V_*$ both retain a term exactly when the largest frequency belongs to $V_*$. They cancel in this case. The preceding weight comparison on the remaining terms yields
\[
 \|\mathcal B V_*\|_2\leqslant2\|\mathcal A\|_0\|Y\|_0\|V_*\|_0 .
\]
Expand $F(\theta,U)=(X(K),\mathcal A Y)$ in powers of $U$, counting the Fourier index of the coefficient among the inputs of each monomial. Since $F_U[h,D]=(\mathcal A h,\mathcal A D+C[h])$ for a vector $h$ and a matrix $D$, the rest of $R$ is $\Pi F-T_{F_U}U$. When $T<H/8$ and the largest frequency belongs to $U$, the output is nonzero and only differentiation of that unique factor meets the paraproduct cutoff. Its contribution therefore cancels exactly. If the coefficient has the largest frequency, use its $w_2$ weight and group the other inputs in the estimate for $w_2(H+T)$. By analyticity, the Taylor coefficients of degree $l$ have norm at most $C^{l+1}$ in $\mathcal X_2$, uniformly in $J$. The at most $l+1$ terms per monomial sum on a fixed ball, also after differentiation on a smaller ball. This proves analyticity into $\mathcal X_2$, and \eqref{eq:rem} follows from the vanishing at $\e=U=0$ established above.

\stephead{Uniform estimates}
Fix a finite integer $p\geqslant1$ and put $b_p=d_0(p+2)$. Choose $0<\delta\leqslant s/(200b_p)$. Up to $p$ derivatives in the real and imaginary parts of $\sigma$, also with one additional difference quotient in $\Omega$ at fixed $U,\xi,\e,\sigma$, the multipliers are bounded by
\[
C_{p,\alpha}K_k^{b_p}\exp\{2b_p(K_k^{1/8}+\delta J\mathbf1_{K_k\geqslant J})\} .
\]
Indeed the scalar cutoff quotient as a function of $p_k$ has real derivatives of order $l$ bounded by $C_l h_{k,J}^{-d_0(l+1)}$ by scaling. The adjugate and each differentiated polynomial $p_k$ cost at most $C_p K_k^{d_0}$ on bounded parameter sets. For the difference quotient we can integrate the derivative along the segment since the regularized formula is smooth even at $p_k=0$. These bounds hold on a complex ball in $U,\xi,\e$, with holomorphic dependence there.

For $t=|k|_1$ and $j=1,2$,
\[
 \frac{w_{j-1}(t)}{w_j(t)}
 \leqslant\exp\{-\sqrt t/50-sJ\mathbf1_{K_k\geqslant J}/50\}.
\]
Indeed $K_k\geqslant J$ implies $t\geqslant J/2>\lambda_2 J$, so both caps are attained. The product of the two bounds retains a factor $e^{-sJ/100}$ above the threshold and has a summable tail in $k$ uniformly in $J$. Hence $\mathscr I:\mathcal X_j\to\mathcal X_{j-1}$ has the asserted parameter bounds, with differentiation justified by finite Fourier approximation.

Write $R=(R_1,R_2)$ and put $B_i=T_Y\mathscr I_i T_Y^{-1}$ for the two blocks $\mathscr I_i$ of $\mathscr I$. The map $\Phi:U\mapsto U'$ of \eqref{eq:fp} is
\[
 w'=-B_1R_1,\qquad Z'=-B_2(R_2+T_Cw').
\]
The first row maps the remainder into $\mathcal X_1$, which $T_C$ preserves. The second row then takes values in $\mathcal X_0$. By \eqref{eq:rem} and the holomorphic bounds above,
\[
 \|w'\|_1+\|Z'\|_0\leqslant C(|\e|+\|U\|_0^2),\qquad
 \|D_U\Phi\|_{0\to0}\leqslant C(|\e|+\|U\|_0).
\]
Thus for small $|\e|$ the map contracts a fixed small closed ball into itself with constant at most $1/2$. Its fixed point has norm $\mathcal O(|\e|)$ and is holomorphic in $\e,\xi$. Subtracting the equations at two frequencies yields a uniform Lipschitz bound in $\Omega$. At each positive order of real differentiation in $\sigma$ the highest derivative is multiplied by $\Id-D_U\Phi$, whose inverse has norm at most two. The other terms involve only lower derivatives of the solution and derivatives of $\Phi$, controlled in $U$ by Cauchy's formula. Repeating the subtraction for the differentiated equations, we obtain by induction the same uniform Lipschitz bounds through order $p$. For fixed $J$ all finite orders are available since the factor involving $J$ then costs only a constant.

If the cutoffs are locally one for $0<|k|_1\leqslant L$, every mixed spectral derivative of the fixed point through order $p$ containing a Wirtinger derivative $\partial_{\bar\sigma_i}$ is $\mathcal O(e^{-cL})$ in norm zero with $\varrho$ replaced by $\varrho/2$. Indeed the contraction at the smaller width has the same fixed point by uniqueness. An explicit barred derivative of a multiplier is supported on $|k|_1>L$. Apply it to data bounded at the larger width to gain $e^{-\varrho L/2}$, then use the remaining operators and $(\Id-D_U\Phi)^{-1}$ at the smaller width. Every other inhomogeneous term in the differentiated equation contains a lower derivative with a barred index, so induction applies. The same estimates hold for $c,N$ and their holomorphic parameter derivatives on smaller balls.

\subsubsection{The limiting equations and the residual}\label{sec:finite}

Let $\mathcal F_\infty$ be \eqref{eq:full} with $c,N$ evaluated at the fixed point of Section~\ref{sec:hour-physical}, and form $\mathcal H_\infty$ as in \eqref{eq:SF1}, using Wirtinger derivatives in $\sigma$. Write $\mathcal J=(\mathcal F,\mathcal H)$ with the corresponding superscript or subscript. Let $B_\sigma$ bound the orders of the spectral derivatives used in these rows. The full Taylor series of $\mathcal J_\infty$ at $(\tau,\sigma)=(0,0)$ equals $\mathcal J^{\rm f}$, with $\xi$ still independent. Indeed each mode separately has the uncut Taylor series there, even though the cutoff neighborhoods may shrink with the mode. Differentiation of the contraction is justified by the preceding estimates for fixed $J$, and uniqueness in the formal recursion identifies all coefficients.

\stephead{Solving the square system}
Write $\widehat\Delta_j=\Delta_j(\widehat\sigma(\tau))=c_j\tau^{e_j}+\cdots$ for the nonzero formal shifts. Choose an integer $\ell$ exceeding $\nu$, all $e_j$ and all separation orders of the means. Put $d=\ell+\nu+3$ and take $p\geqslant B_\sigma+d+2$ in Section~\ref{sec:hour-physical}, using the maximum over the finitely many branches before fixing $\delta$. For $H_d$ the truncation of $\mathcal J^{\rm f}$ in $(\tau,\sigma)$ to total degree $<d$, Taylor's formula yields
\begin{equation}\label{eq:jetcompare}
 \mathcal J_\infty-H_d=\mathcal O((|\tau|+|\sigma|)^d).
\end{equation}
The estimate holds uniformly in $J$, also in the Lipschitz norm in $\Omega$, with $i$ powers lost for $i=1,2$ real derivatives in $(\tau,\sigma)$. Derivatives in $\xi$ cost no powers by Cauchy's formula. Put $P_N=[\widehat\eta]_{\leqslant N}$, $P=P_{\ell+\nu+1}$ and $C=[D_\eta\mathcal H^{\rm f}(\tau,\widehat\eta)]_{\leqslant\nu}$. By \eqref{eq:SF1}, $\tau^\nu C^{-1}$ is holomorphic at zero. For $|v|\leqslant1$,
\begin{equation}\label{eq:jointN}
 \mathcal N(\tau,v)=\tau^{-\ell}C^{-1}\mathcal H_\infty(\tau,P+\tau^\ell v)
 =v+\tau\mathcal R(\tau,v),
\end{equation}
where $\mathcal R$ is bounded in real $C^1$ and Lipschitz in $\Omega$, uniformly in $J$. Indeed the square rows of $H_d$ at $P$ have order at least $\ell+\nu+2$ and derivative $C+\mathcal O(\tau^{\nu+1})$. Higher powers of $v$ carry $\tau^{2\ell}$ with $2\ell\geqslant\ell+\nu+1$. These holomorphic terms retain uniform Lipschitz bounds by division on a small fixed circle. Since $\sigma=\mathcal O(|\tau|)$, the contribution of \eqref{eq:jetcompare} to $\mathcal R$ is $\mathcal O(|\tau|^2)$ with first derivatives $\mathcal O(|\tau|)$.
These orders persist in the Lipschitz norm after substitution. Indeed the $\sigma$ component of $P$ vanishes at zero for every frequency, so its Lipschitz seminorm is $\mathcal O(|\tau|)$. This compensates for the extra spectral derivative in a difference quotient, while the $\xi$ component has bounded Lipschitz seminorm.

For $|\tau|<t_*<1$ small, $v\mapsto-\tau\mathcal R(\tau,v)$ is a contraction with constant at most $1/2$. Its fixed point $v_\infty=\mathcal{O}(|\tau|)$ has bounded real first derivatives and is Lipschitz in $\Omega$. Put $\eta_\infty=P+\tau^\ell v_\infty=(\xi_\infty,\sigma_\infty)$ and $F=\mathcal F_\infty(\tau,\eta_\infty)$. For fixed $J$ and any $N\geqslant\ell+\nu+1$, Taylor expansion through order $N$ and the formal identities yield $\mathcal J_\infty(\tau,P_N)=\mathcal{O}_{N,J}(|\tau|^{N+1})$ as $\tau\to0$, on a neighborhood which may depend on $N,J$. Hence
\[
 |\eta_\infty-P_N|\leqslant 2|\tau|^\ell
 |\mathcal N(\tau,(P_N-P)/\tau^\ell)|\leqslant C_{N,J}|\tau|^{N+1-\nu},
\]
whence $|F|\leqslant C_{N,J}|\tau|^{N+1-\nu}$ by the bounded first derivatives of $\mathcal F_\infty$. Thus $F$ vanishes to every order. Write $\Delta_j(\Omega,\tau)=\Delta_j(\sigma_\infty)$, suppressing $J$. Since $\ell>e=e_j$, with $c=c_j$ we have
\begin{equation}\label{eq:RE2}
 \Delta_j=c\tau^e+\mathcal{O}(|\tau|^{e+1}),\quad
 D_\tau\Delta_j=ec\tau^{e-1}\Id_\C+\mathcal{O}(|\tau|^e),\quad
 \operatorname{Lip}_\Omega\Delta_j\leqslant C|\tau|^e .
\end{equation}
Here $D_\tau$ is the real differential.

\stephead{Holomorphic approximation}
We use the Cauchy transform to approximate $F$ by a holomorphic function with a prescribed order of vanishing.

\begin{lemma}\label{lem:weighted}
Let $U$ be a bounded plane domain, $f\in C^1(U)$ and $W$ holomorphic in $U$ with $Wf$ continuous on $\overline U$. Then
\begin{equation}\label{eq:wmax}
 \|Wf\|_U\leqslant\|Wf\|_{\partial U}
     +C\operatorname{diam}(U)\|W\partial_{\bar z}f\|_U .
\end{equation}
In particular, suppose that $|f|\leqslant1$ and $|\partial_{\bar z}f|\leqslant E_0$ on the disc $B(a,4r)$, where $r\leqslant1$. If $|f|\leqslant b$ on $B(a,r)$, then $|f|\leqslant C(b+rE_0)^{1/2}$ on $B(a,2r)$.
\end{lemma}

\begin{proof}
For bounded measurable $u$ on a bounded open set $U$ put
\[
 \mathcal C_U u(z)=\frac1\pi\int_U\frac{u(\zeta)}{z-\zeta}\,dA(\zeta),
 \qquad \|\mathcal C_U u\|_{\overline U}\leqslant 2\operatorname{diam}(U)\|u\|_U ,
\]
where $dA$ denotes plane area. The bound follows by polar integration. The transform is continuous since translates of the kernel converge locally in $L^1$ as the translation tends to zero. For $u=W\partial_{\bar z}f$ bounded, the Cauchy--Green formula on interior discs shows that $Wf-\mathcal C_U u$ is holomorphic, since the integral off each disc is holomorphic inside it. The maximum principle yields \eqref{eq:wmax}. On $U=B(a,4r)$ take $W=1$ and apply the three-circles theorem~\cite{Con78} to $f-\mathcal C_U u$ at radii $r,2r,4r$, taking the outer limit from below. The resulting bound for $f$ on $B(a,2r)$ is
$(b+16rE_0)^{1/2}(1+16rE_0)^{1/2}+16rE_0$, which suffices when $b+rE_0\leqslant1$. Otherwise use $|f|\leqslant1$.
\end{proof}

For $L\geqslant1$ let $D_L$ be the open subset of $|\tau|<t_*$ where every factor of $\Psi_{\sigma_\infty}(\ell_k)$ exceeds $h_{k,J}$ in modulus for $0<|k|_1\leqslant L$.

This set need not be connected.
Writing $\ord_0$ for the minimum of the componentwise orders at zero, we obtain for every integer $0\leqslant q\leqslant\sqrt L$ a holomorphic mapping $f_L$ on $D_L$ such that
\begin{equation}\label{eq:dbar}
 \ord_0 f_L\geqslant q,\quad \|F-f_L\|_{D_L}\leqslant C e^{-cL} .
\end{equation}
Indeed, for $0\ne\tau\in D_L$ put $\Lambda=\max\{L,c_0\log^8(1/|\tau|)\}$. Then $\tau\in D_\Lambda$ since $\gamma_* e^{-K_k^{1/8}}$ exceeds twice the modulus of every shift for $|k|_1\leqslant c_0\log^8(1/|\tau|)$ by \eqref{eq:RE2}, for small $c_0,t_*$ and $\alpha<\gamma_*/2$. The estimate for barred derivatives in Section~\ref{sec:hour-physical} yields $|\partial_{\bar\eta}\mathcal J_\infty|\leqslant C e^{-c\Lambda}$, including the spectral derivatives used in the square system.

At fixed $\eta$ the equations are holomorphic in $\tau$. Since $C^{-1}\partial_\eta\mathcal H_\infty=\partial_v\mathcal N=\Id+\mathcal{O}(|\tau|)$, we obtain by implicit differentiation
\[
 \partial_{\bar\tau}\eta_\infty
 =-(\partial_\eta\mathcal H_\infty)^{-1}
   (\partial_{\bar\eta}\mathcal H_\infty)\overline{\partial_\tau\eta_\infty}.
\]
Thus $\|(\partial_\eta\mathcal H_\infty)^{-1}\|\leqslant C'|\tau|^{-\nu}$ and the chain rule for $F$ implies
\[
 |\tau^{-q}\partial_{\bar\tau}F|
 \leqslant C|\tau|^{-q-\nu}e^{-c\Lambda}
 \leqslant C'e^{-c'L} ,
\]
as $(q+\nu)\log(1/|\tau|)=\mathcal{O}(\Lambda^{5/8})$. Using the transform in the proof of Lemma~\ref{lem:weighted} componentwise, set
\[
 f_L(\tau)=F(\tau)-\tau^q\mathcal C_{D_L}
       \big(\zeta^{-q}\partial_{\bar\zeta}F\big)(\tau).
\]
At $\zeta=0$ take the integrand data to be zero. Since $t_*<1$, the integral bound proves the estimate in \eqref{eq:dbar}. As in the lemma, $f_L(\tau)/\tau^q$ is holomorphic away from zero. It is bounded near zero by flatness of $F$ for fixed $J,q,\Omega$ and the integral bound, so the singularity is removable. No uniform estimate on the higher Taylor coefficients is needed for this step.

On any open subset of $\bigcap_L D_L$, letting $L\to+\infty$ in the derivative estimates shows that $F$, $\eta_\infty$ and all shifts are holomorphic. When $m=1$ or all shifts vanish this intersection contains a disc about zero, where $F=0$ by flatness.

\subsubsection{Propagation of the residual at auxiliary frequencies}\label{sec:hourflag}

Fix one piece $E$, branch and $J$, with $m\geqslant2$ and $\mathcal E=\{e_j\}$ nonempty. Consider a sector about a ray of argument $\phi$ where $|\Im(c_j e^{\mathrm i e_j\arg\tau})|\geqslant\gamma_1>0$ for all $j$ on $E$. This lower bound persists with $\gamma_1$ halved at sufficiently close auxiliary frequencies. Take $M>1+\sup_j|c_j|$ on the piece. After shrinking the neighborhood and $t_*$, \eqref{eq:RE2} yields $|\Delta_j|\leqslant M|\tau|^{e_j}$ and $|\Im\Delta_j|\geqslant\gamma_1|\tau|^{e_j}/4$. Comparing $|\Delta_j|$ with $|k\cdot\Omega|/2$, we see that each divisor has modulus at least $\min(1/2,\gamma_1/(8M))|k\cdot\Omega|$. This constant depends only on the formal leading terms and the sector. We may therefore choose $\alpha$ first and shrink $t_*$ last, so the sector lies in every $D_L$ and $F$ is holomorphic there.

Normalize the components of $F,f_L$ by a common bound. Let $B_0,\ldots,B_n$ be discs with $B_{i+1}\subset 2B_i$ for $0\leqslant i<n$, where dilations are concentric. If $g$ is holomorphic and bounded by one on each $4B_i$ for $0\leqslant i<n$, successive applications of the three-circles theorem (see Conway~\cite{Con78}) yield
\begin{equation}\label{eq:chain}
 \|g\|_{B_n}\leqslant \|g\|_{2B_{n-1}}\leqslant \|g\|_{B_{n-1}}^{1/2}\leqslant\cdots\leqslant \|g\|_{B_0}^{2^{-n}} .
\end{equation}

\stephead{An approximation of the frequency}
Fix $\omega\in E$ and relabel the coordinates so that $\omega_1\ne0$. We shall specify $w\in[0,1]^m$ below. For integers $P\to+\infty$ put
\begin{equation}\label{eq:FF1}
 a=P^{-\lceil\log P\rceil},\quad v_P=\frac{\operatorname{round}(P\omega)}P,\quad
 \Omega_P=v_P+(0,a,\ldots,a^{m-1})+a^m w .
\end{equation}
Here $\operatorname{round}$ denotes componentwise rounding to a nearest integer. We may choose $w$ with $\dist(k\cdot w,\Z)\geqslant c K_k^{-m-1}$ for $k\ne0$, since the excluded strips have total measure at most $2c\sum_{k\ne0}K_k^{-m-1}$ by integration in a nonzero coordinate. As $a^{-m}\Omega_P-w\in\Z^m$, we have $|k\cdot\Omega_P|\geqslant c a^m K_k^{-m-1}$. For $|k|_1\leqslant P^{1/(2\kappa+2)}$ proximity preserves half the Diophantine lower bound of $\omega$. For larger modes the last estimate dominates $e^{-K_k^{1/8}}$ since $\log(1/a)=\mathcal{O}((\log P)^2)$. Thus $\Omega_P\in\mathcal D_*(\gamma_*)$ for large $P$, and Lemma~\ref{lem:FR} applies.

For each fixed $K>0$, set $L=\lfloor P^K\rfloor$. If $0<|k|_1\leqslant L$ and $k\cdot v_P\ne0$, we have $|k\cdot\Omega_P|\geqslant1/(2P)$ since $k\cdot v_P\in P^{-1}\Z$. Otherwise, for the same range of nonzero modes,
\begin{equation}\label{eq:FF2}
 \frac{a^i}{2}\leqslant |k\cdot\Omega_P|\leqslant2P^K a^i,
\end{equation}
where $i+1$ is the first index after $1$ with $k_{i+1}\ne0$. These bounds follow from $P^{K+1}a\to0$ and $(v_P)_1\ne0$.

\stephead{Propagation between the radii}
List the distinct $i/e$ for $1\leqslant i<m$, $e\in\mathcal E$, as $\beta_1>\cdots>\beta_s$. With $c_0>0$ sufficiently small independently of $K$, put $r_j=c_0 a^{\beta_j}$, $R_j=P^{2K}a^{\beta_j}$ and $r_{s+1}=P^{-2}$. Then $D_L$ at $\Omega_P$ contains
\begin{equation}\label{eq:FF3}
 |\tau|<4r_1,\quad \frac{R_j}{4}<|\tau|<4r_{j+1},\quad 1\leqslant j\leqslant s.
\end{equation}
Indeed, on $|\tau|\leqslant4P^{-2}$ a shift is smaller than half a divisor of size at least $1/(2P)$. In \eqref{eq:FF2} a shift of order $e$ can be comparable to the divisor within a factor two only for $c a^{i/e}\leqslant |\tau|\leqslant C P^{K/e}a^{i/e}$, by \eqref{eq:RE2}. These intervals miss \eqref{eq:FF3} for small $c_0$ and large $P$, since $R_j/r_{j+1}\to0$. Hence the shifted divisors have at least half the unshifted lower bound, which proves the inclusion for small $\alpha$.

Let $B(r)$ be the disc of radius $\theta r$ about $r e^{\mathrm i\phi}$, with $0<\theta<1/8$ small enough that its fourfold disc lies in the sector for $r<t_*/2$. For each $1\leqslant j\leqslant s+1$ and every fixed $M>0$, we claim that for large $P$
\begin{equation}\label{eq:FF4}
 \sup_{B(r_j)}|F(\Omega_P,\cdot)|\leqslant e^{-P^M}.
\end{equation}
Choose $K>2M+4$ and use $q=\lfloor\sqrt L\rfloor$. For $j=1$ Schwarz's lemma on the first disc of \eqref{eq:FF3} bounds $f_L$ on $B(r_1)$ by $2^{-\lfloor\sqrt L\rfloor}$, so \eqref{eq:dbar} suffices.

Suppose \eqref{eq:FF4} holds at $r_j$ for every $M$. We first move to $R_j$ along the ray. Increasing the radius by factors of $1+\theta/2$ (shortening the last step) takes $n=\mathcal{O}_K(\log P)$ steps. Each new disc lies in the preceding doubled disc since $(1+\theta)/2<1$. As $2^n\leqslant P^{C_K}$, apply \eqref{eq:FF4} at $r_j$ with exponent $K+C_K+1$. Then \eqref{eq:chain} for $F$ yields a bound $e^{-P^K}$ on $B(R_j)$. We may increase the exponent at $r_j$ because $r_j$ and $\Omega_P$ are independent of $K$.

By \eqref{eq:dbar}, $|f_L|\leqslant C e^{-cL}$ on $B(R_j)$. The same estimate with a smaller $c$ holds on $|\tau|=R_j$ by \eqref{eq:chain}. Indeed, starting with $B(R_j)$, we can cover the circle by a bounded number of discs of radius $\theta R_j$ with successive centers at most $\theta R_j$ apart. Their fourfold enlargements lie in the annulus in \eqref{eq:FF3}. On the annulus $R_j\leqslant|\tau|\leqslant2r_{j+1}$ apply the maximum principle to $(2r_{j+1}/\tau)^q f_L$. Its modulus is at most one on both circles, since on the inner circle the extra factor costs only $\exp(\mathcal O_K(\sqrt L(\log P)^2))$. Hence on $B(r_{j+1})$,
\[
 |F|\leqslant ((1+\theta)/2)^q+C e^{-cL}\leqslant e^{-P^M}.
\]
This proves \eqref{eq:FF4} at $r_{j+1}$. From $P^{-2}$ to any fixed radius below $t_*/2$, another $\mathcal{O}(\log P)$ steps along the ray suffice. Thus $F(\Omega_P,\cdot)$ tends to zero on the ray, and $F(\omega,\cdot)$ vanishes throughout the sector by continuity and the identity theorem.

\subsubsection{Vanishing at real parameters}\label{sec:hourrealend}

Fix $\omega\in E$ and write $\e=t^Q$. By Lemma~\ref{lem:SF} choose $\phi>0$ uniformly on the piece with $2e_j\phi<\pi/4$ and $|\Im(c_j e^{\mathrm i e_j y})|$ bounded below by a positive constant for $0\leqslant y\leqslant2\phi$ whenever $c_j$ is nonreal.
Thus the sector of Section~\ref{sec:hourflag} can be taken about the ray of argument $\phi$, and only shifts with real $c_j$ require a test along the arc to $t$.

For $k\ne0$ put
\[
 H_k=H_{k,J}=c_H\exp(-K_k^{1/8}/3-\delta J\mathbf1_{K_k\geqslant J}),\quad h_k=h_{k,J}.
\]
Choose $c_H$ and then $\alpha$ sufficiently small that $H_k\leqslant\frac14\min\{1,\gamma K_k^{-\kappa}\}$ and $h_k\leqslant H_k^2/4$.

\begin{lemma}\label{lem:RE}
Let $\omega\in E$. For all sufficiently small $t>0$ the conditions
\begin{equation}\label{eq:RE5}
 \min_{0\leqslant y\leqslant\phi}
 |k\cdot\omega-\Delta_j(\omega,t e^{\mathrm i y})|\geqslant H_{k,J},
 \quad k\ne0,\quad c_j\in\R,
\end{equation}
imply $F(\omega,t)=0$ and inactivity of all cutoffs at the solution.
For each $k,j$ the measure of failure in $E$ at fixed $t$ and its length in $0<\e=t^Q\leqslant a$ at fixed $\omega$ are bounded, respectively, by
\begin{equation}\label{eq:measure}
 \frac{C H_{k,J}}{|k|_2},\quad
 \frac{Ca H_{k,J}}{|k\cdot\omega|},
\end{equation}
where $|k|_2$ is the Euclidean norm. The constants are independent of $J$.
\end{lemma}

\begin{proof}
For a tested shift put $e=e_j$. In the convex sector $0\leqslant\arg z\leqslant e\phi$ the real differential of $z\mapsto\Delta_j(\omega,z^{1/e})$ is $c_j\Id_\C+\mathcal{O}(|z|^{1/e})$ by \eqref{eq:RE2}. For $0\leqslant\arg\tau,\arg\tau'\leqslant\phi$, integration on segments and differentiation along the arc yield
\begin{equation}\label{eq:arc}
 |\Delta_j(\omega,\tau)-\Delta_j(\omega,\tau')|\asymp|\tau^e-(\tau')^e|,\quad
 |\partial_y\Im\Delta_j(\omega,t e^{\mathrm i y})|\geqslant c t^e .
\end{equation}
Indeed the angular derivative of the imaginary part is $ec_j t^e\cos(ey)+\mathcal{O}(t^{e+1})$.
Suppose that the divisor bound fails at two frequencies a distance $l$ apart on a line parallel to $k$, with corresponding angles $y,y'$. Comparing the imaginary and real parts, we deduce from \eqref{eq:RE2} and \eqref{eq:arc} that
\[
 t^e|y-y'|\leqslant C(H_k+t^e l),\quad
 |k|_2 l\leqslant 2H_k+Ct^e(l+|y-y'|).
\]
Absorbing $Ct^e l$ and integrating over these lines proves the first bound.
For two excluded radii at fixed $\omega$ with $s^Q\leqslant t^Q\leqslant a$, \eqref{eq:arc} implies $t^e-s^e\leqslant CH_k$ and $|k\cdot\omega|\leqslant Ct^e$ since $H_k\leqslant |k\cdot\omega|/4$. Using $1-x^p\leqslant\max\{1,p\}(1-x)$ for $x\in[0,1]$ and $p>0$, we obtain
\[
 t^Q-s^Q\leqslant a\max\{1,Q/e\}(1-(s/t)^e)\leqslant CaH_k/|k\cdot\omega| .
\]

\stephead{Passage across a real shift}
Under \eqref{eq:RE5} all factors exceed their thresholds throughout the arc.
By Section~\ref{sec:finite}, $F$ and the shifts are holomorphic on any open set where this holds.
For $m=1$ or in the absence of nonzero shifts the common disc suffices. Otherwise Section~\ref{sec:hourflag} shows that $F$ vanishes near $t e^{\mathrm i\phi}$.

Suppose $F(t)\ne0$, suppressing $\omega,J$.
In $|s-t|<d$ the radii satisfying \eqref{eq:RE5} with $H_k^{3/2}$ in place of $H_k$ have positive measure for sufficiently small $0<d<t/2$.
Indeed, the modified condition can fail only if $H_k\leqslant C_t d$ by \eqref{eq:RE2}. Thus \eqref{eq:arc} bounds the excluded length by
\[
 C_t\sum_{H_k\leqslant C_t d} H_k^{3/2}\leqslant C'_t d^{5/4}\sum_{k\ne0}H_k^{1/4}=o(d).
\]
For small $d$ we also have $F(s)\ne0$ by continuity. Set $y_s=\sup\{y\in[0,\phi]:F(s e^{\mathrm i y})\ne0\}$ and $\tau_s=s e^{\mathrm i y_s}$. Then $0<y_s<\phi$ and $F(\tau_s)=0$.
At least one nonzero shift is real at $\tau_s$. Otherwise all nonzero shifts have imaginary parts bounded away from zero locally. Since $h_k\to0$, only finitely many strict inequalities then need to be preserved by continuity. Holomorphy and the zeros just above $y_s$ would imply vanishing in a neighborhood of $\tau_s$.
The supremum is measurable by restriction to rational angles. Only finitely many sets of indices of real nonzero shifts can occur at $\tau_s$. By inner regularity choose a compact set $S$ of positive length on which this index set is constant, and take a density point $s_0\in S$.

For these shifts write $Z_i=-\operatorname{sgn}(c_i)\Delta_i$ and fix one index $j$ among them.
By \eqref{eq:arc}, $y\mapsto\Im\Delta_j(\omega,s e^{\mathrm i y})$ is strictly monotone on $[0,\phi]$. Its zero is therefore unique, so the local $C^1$ function supplied by the implicit function theorem agrees with $y_s$ for all $s\in S$ near $s_0$. The first estimate in \eqref{eq:arc} then implies that $x_s=Z_j(\tau_s)\in\R$ satisfies $|x_s-x_{s'}|\geqslant c_{s_0}|s-s'|$ locally.
Use $z=Z_j(\tau)$ as a local real $C^1$ coordinate at $\tau_{s_0}$.
At the crossing, $\sin(e_j y_{s_0})=\mathcal{O}(s_0)$ by \eqref{eq:RE2}. Since $e_j\phi<\pi/4$, we have $y_{s_0}=\mathcal{O}(s_0)$ and
\[
 DZ_i(\tau_{s_0})=-e_i|c_i|s_0^{e_i-1}(\Id_\C+\mathcal{O}(s_0)).
\]
Thus on a small disc $D(Z_i\circ Z_j^{-1})$ differs from $\lambda_i\Id_\C$ by at most $\lambda_i/10$, where $\lambda_i=e_i|c_i|s_0^{e_i-e_j}/(e_j|c_j|)$.
For $s\in S$ near $s_0$ and $|\Re z-x_s|<\Im z$ in this disc, integrate from $x_s$ to $z$. Since $\Im z>|z-x_s|/\sqrt2$ and $1/\sqrt2-1/10>1.1/2$, we obtain
\[
 |\Im Z_i(\tau)|\geqslant\frac{1}{2}|Z_i(\tau)-Z_i(\tau_s)|,\quad
 |k\cdot\omega-\Delta_i(\tau)|\geqslant H_k^{3/2}/3>h_k .
\]
Indeed the imaginary part controls the change from the real value at $\tau_s$ by the first inequality. The triangle inequality then bounds $|k\cdot\omega-\Delta_i(\tau_s)|$ by three times the divisor at $\tau$. The remaining shifts stay above threshold locally as before.

Restrict $S$ to a small closed interval about $s_0$. Then $A=\{x_s:s\in S\}$ has positive length and $\mathcal V(A,h)$ lies in the disc for some $h>\operatorname{diam}A$.
All factors exceed their thresholds on the preimage of this domain, so both $F$ and $Z_j$ are holomorphic there. Since $DZ_j$ is invertible, $F\circ Z_j^{-1}$ is holomorphic on $\mathcal V(A,h)$. Its continuous boundary values vanish on $A$. The boundary uniqueness argument preceding Lemma~\ref{lem:FR} thus implies that it vanishes identically.
As $y$ decreases past $y_{s_0}$ the arc in the $z$ coordinate enters this cone, since its derivative in $-y$ is $\mathrm i e_j|c_j|s_0^{e_j}(1+\mathcal{O}(s_0))$ at the crossing.
This contradicts the definition of $y_{s_0}$.
\end{proof}

\subsubsection{Realization of the tori and estimates of the exceptional sets}\label{sec:extra}

\stephead{Recovering the tori}
By Lemma~\ref{lem:RE}, a pair satisfying \eqref{eq:RE5} has $F=0$ with all cutoffs inactive. Thus $c=0$ and $\chi_N=\Psi_{\sigma_\infty}$. Each multiplier \eqref{eq:PH5} is exact, so \eqref{eq:para-id} at the fixed point yields $E_K=E_Y=0$ and $D_\omega K=X(K)$.

By the choice of real coordinates for the roots,
$\Psi_{\bar\sigma}(\bar\zeta)=\overline{\Psi_\sigma(\zeta)}$ and $\ell_{-k}=\overline{\ell_k}$.
Thus \eqref{eq:PH5} commutes with conjugation accompanied by $k\mapsto-k$.
The map in \eqref{eq:fp} preserves this symmetry, as do the Wirtinger derivatives in $\mathcal H_\infty$ since $\partial_\sigma^\beta\overline{f(\bar\sigma)}=\overline{(\partial_\sigma^\beta f)(\bar\sigma)}$.
For real $t$, uniqueness in the contraction following \eqref{eq:jointN} implies that $\eta_\infty$ is real.
The embedding is therefore real.

In the notation of \eqref{eq:embedding}, the common strip estimate on a fixed piece yields $\|u\|_{C^1}+\|v\|_{C^1}+\|p-\av{p}\|_{C^1}=\mathcal{O}(\e)$. The mean action differs from $I_*(\omega)$ by $\mathcal{O}(t)$, which suffices. The fast projection is a local diffeomorphism of degree one, hence a diffeomorphism. If two embeddings have the same image, the transition map commutes with $\theta\mapsto\theta+s\omega$. Since every orbit is dense, this map is a translation (see Arnold~\cite{Arn89}). Such translations preserve both means, the angular one modulo $2\pi\Z^r$. Each actual joint mean differs from its prescribed polynomial by $\mathcal{O}(t^{\ell+1})$. Since $\ell$ exceeds all separation orders, the images are distinct.

\stephead{The two exceptional sets}
Let $\mathcal G$ be the union over integers $J\geqslant2$ of the sets of pairs in $E\times(0,a_0)$ satisfying \eqref{eq:RE5} on all $N_*$ branches. Each set in this union is relatively closed by continuity and compactness of the arcs. Although the shifts may depend on $J$, we can choose $a_0$ and the constants in \eqref{eq:RE2} and \eqref{eq:measure} independently of $J$.

For $m=1$ the common disc argument after \eqref{eq:dbar} applies on each piece and also at any fixed $\omega\ne0$ satisfying the hypotheses at the prescribed center, by the fixed-frequency construction in Lemma~\ref{lem:SF}. Since $|k\omega|\geqslant|\omega|$, we obtain $r+1$ tori for all sufficiently small positive parameters, and $2^r$ if \eqref{eq:corank} holds at this frequency.

Suppose $m\geqslant2$ and denote the eigenvalues of $\mathrm iN^{\rm f}$ by $\widehat\mu_i$. As zero is an eigenvalue, each nonzero $\widehat\mu_i$ is itself a shift by Section~\ref{sec:flag-select} and hence belongs to $\C[[\tau]]$. The identity $N_0(z)^2=0$ at every center implies that $(\mathrm iN^{\rm f})^2=\mathcal{O}(\e)$ even on moving branches. Every eigenvalue of $\mathrm iN^{\rm f}$ thus has order at least $1/2$ in $\e$, since $\widehat\mu_i^2/\e$ satisfies the monic characteristic equation of $(\mathrm iN^{\rm f})^2/\e$ over $\C[[\tau]]$. The same holds for their pairwise differences, so every nonzero shift has $e_j/Q\geqslant1/2$. By \eqref{eq:RE2} and $H_{k,J}\leqslant|k\cdot\omega|/4$, failure at $0<\e\leqslant a$ requires
\begin{equation}\label{eq:firstmode}
 |k\cdot\omega|\leqslant C\sqrt a,\quad
 K_k\geqslant n_\omega(C\sqrt a)\geqslant c a^{-1/(2\kappa)} .
\end{equation}
For the frequency section at $\e$ take $a=\e$ and $J=\lfloor c a^{-1/(2\kappa)}\rfloor$. For the parameter section at $\omega$ take $J=n_\omega(C\sqrt a)$ throughout $(0,a]$. In either case every failing mode has $K_k\geqslant J$, so \eqref{eq:measure} bounds the respective quantities $|E\setminus\mathcal G_\e|$ and $a^{-1}|(0,a)\setminus\mathcal G^\omega|$ by
\[
 C e^{-\delta J}\sum_{k\ne0} K_k^\kappa e^{-K_k^{1/8}/3}\leqslant C'e^{-\delta J}.
\]
This proves \eqref{eq:pure} and the analogue of \eqref{eq:arith} for $\mathcal G^\omega$ on each piece, uniformly on any fixed finite collection with the same $\kappa$.

\stephead{A single measurable family}
For $m\geqslant1$, slicing parallel to $k$ yields
\[
 |B\setminus\mathcal D(\gamma,\kappa)|
 \leqslant C_B\gamma\sum_{k\ne0}\frac{\langle k\rangle^{-\kappa}}{|k|_1}
 \leqslant C_{B,\kappa}\gamma .
\]
Thus the pieces $E_i$ of Lemma~\ref{lem:SF} for $\mathcal D(\gamma/l,\kappa)$, $l\geqslant1$, cover $B$ up to a null set. In each corresponding $\mathcal G_i$ decrease the parameter radius so that all the $C^1$ displacements in Theorem~\ref{thm:main} are less than $1/i$. Set
\[
 B_\e=\bigcup_{i\geqslant1}(\mathcal G_i)_\e .
\]
This family is measurable in $(\omega,\e)$. Take all $N_*$ embeddings from the first available piece, using the least admissible $J$ on that piece. The displacements tend uniformly to zero since they do so on every finite collection and are bounded by $1/i$ on the remaining pieces. For every $q$,
\[
 \limsup_{\e\to0^+}|B\setminus B_\e|
 \leqslant\left|B\setminus\bigcup_{i=1}^q E_i\right|
       +\limsup_{\e\to0^+}\sum_{i=1}^q |E_i\setminus(\mathcal G_i)_\e|
 =\left|B\setminus\bigcup_{i=1}^q E_i\right|
\]
by the frequency estimates. Letting $q\to+\infty$ proves the measure assertion.

For $m\geqslant2$ the inclusion $(\mathcal G_i)_\e\subset B_\e$ transfers the parameter estimate to \eqref{eq:arith}. At almost every frequency the same strip estimate yields Diophantine inequalities for a decreasing sequence $\kappa'\to(m-1)^+$ with frequency-dependent constants. For $0<\rho<1/(2(m-1))$, choose $1/(2\kappa')>\rho$. Then $n_\omega(C\sqrt a)\geqslant c_{\omega,\kappa'}a^{-1/(2\kappa')}\geqslant c_{\omega,\kappa'}a^{-\rho}$ for $a<1$, with $B_\e$ unchanged. This proves Theorems~\ref{thm:main}--\ref{thm:corank}.

\begin{remark}
For fixed $I_*$, the perturbations with Morse average at almost every frequency form a dense $G_\delta$ in the supremum norm on a fixed bounded complex neighborhood. We consider bounded holomorphic perturbations real on the real domain.

Add $\sum_{i=1}^r(a_i\cos\beta_i+d_i\sin\beta_i)$ to $P$. At fixed $\omega$ the resulting angular gradient $G$ has parameter derivative of rank $r$ since row $i$ contains $(-\sin b_i,\cos b_i)$ in its own pair of columns. Thus $G^{-1}(0)$ is a $2r$-manifold, and the projection to $(a,d)$ is critical precisely where $D_b G$ is singular. Indeed the kernel of the differential of this projection consists of the vectors $(\delta b,0,0)$ with $D_bG\,\delta b=0$. Sard's theorem~\cite{Sar42} and Fubini's theorem yield density.

For measurability and the $G_\delta$ assertion, the non-Morse functions form a closed subset of $C^2(\T^r)$ by compactness. The average depends measurably on $\omega$ and continuously in this norm on the perturbation by Cauchy's estimates. Hence the indicator of degeneracy is jointly measurable in $(\omega,a,d)$ and upper semicontinuous in $P$ for fixed $\omega$. By Fatou's lemma applied to its complement, the exceptional measure is upper semicontinuous, so its zero set is a $G_\delta$.
\end{remark}

\begin{remark}
For $m\geqslant2$ one can also obtain a logarithmic refinement at almost every fixed frequency. Put $p=m-1$, $X=a^{-1/(2p)}$ and
\[
 L(X)=\log(\mathrm e+X)\big(\log\log(\mathrm e^{\mathrm e}+X)\big)^{1+\xi},
 \quad \xi>0.
\]
The series $\sum_{K\geqslant2}1/(K L(K))$ converges. Writing $K=\langle k\rangle$ and slicing as above, we obtain $|k\cdot\omega|\geqslant c_\omega/(K^pL(K))$ for all $k\ne0$ at almost every frequency. Distinguishing $K\geqslant X$ and $K<X$ in \eqref{eq:firstmode} yields
\[
                 n_\omega(C\sqrt a)\geqslant c'_\omega\frac{X}{L(X)^{1/p}}.
\]
The corresponding bound for the relative length of the exceptional parameters follows by substituting this estimate into \eqref{eq:arith}.
\end{remark}

\subsubsection{Passage to the resonant surface}\label{sec:surface}

Let $\mathcal L$ be the full resonance lattice of rank $r$.
It is saturated, since $qk$ orthogonal to a frequency vector with $q\in\Z\setminus\{0\}$ implies that $k$ is orthogonal to the same vector.
A basis $k_{m+1},\ldots,k_n$ of $\mathcal L$ therefore extends to a unimodular integer basis with column matrix $K_0$.
The angle and action changes $Q'=K_0^\top Q$ and $I'=K_0^{-1}I$ preserve $I\cdot dQ$.
The transformed Hessian is $K_0^\top h_{II} K_0$.
Differentiating \eqref{eq:twist} in the adapted coordinates, we obtain
\[
 h_{II}(I_*)\partial_\omega I_*=\binom{\Id_m}{0}.
\]
Thus $\partial_\omega I_*$ has rank $m$.
On compact subcharts the density $\sqrt{\det((\partial_\omega I_*)^\top \partial_\omega I_*)}$ is bounded above and away from zero.
Consequently the relative measure statement holds also on the corresponding local resonant surface.

\begin{remark}
In Theorem~\ref{thm:weak} the graph in Lemma~\ref{lem:SF} also has a local $C^1$ extension in real frequencies. In the finitely many operations defining $U$, replace each $1/(k\cdot\Omega)$ by $b_k^{-1}\psi((k\cdot\Omega)/b_k)$, where $b_k=2^{-1/2}\gamma_*e^{-\langle k\rangle^{1/8}}$ and $\psi$ is smooth with $\psi(s)=1/s$ for $|s|\geqslant1$. Any fixed strip loss absorbs the derivative bound $C|k|_1 b_k^{-2}$, so the implicit function theorem applies to the extended system.

At a density point of the piece, $h_I(z_0(\omega))-(\omega,0)$ has zero differential since it vanishes on the piece and a nonzero differential would imply nonvanishing in an open cone. Hence $h_{II}(z_0)\partial_\omega z_0=\binom{\Id_m}{0}$, so $h_{II}$ has rank at least $m$ there and $z_0$ is locally an immersion. This does not control images of null sets under an arbitrary measurable $I_*$. Theorem~\ref{thm:weak} uses frequency measure.
\end{remark}

\subsection{An improved rate for degenerate averages}\label{sec:degeneracy}

In \eqref{eq:firstmode} we used the order of all the shifts. However, only those with real leading coefficient enter \eqref{eq:RE5}. We shall use this distinction to improve the exponent in Theorem~\ref{thm:quant} for $m\geqslant2$. On a fixed piece let $\sigma_*$ be the least $e_j/Q$ among the shifts with real leading coefficient on the selected branches, with the empty minimum equal to infinity. Equivalently,
\[
 \sigma_*=\min_i\ord_\e\Re\widehat\mu_i ,
\]
where we take all eigenvalues of $\mathrm iN^{\rm f}$ on those branches, use coefficientwise real parts and set $\ord_\e=\ord_\tau/Q$.
Indeed a shift with real leading term has the order of its real part, which is at least the minimum on the right. Conversely, the spectrum is closed under conjugation by reality of $N^{\rm f}$ and symmetry about zero, so every nonzero $2\Re\widehat\mu_i=\widehat\mu_i-(-\overline{\widehat\mu_i})$ is itself a shift.

If $\sigma_*=\infty$ there is no exclusion on the piece. Otherwise, failure of \eqref{eq:RE5} for $0<\e\leqslant a$ implies $|k\cdot\omega|\leqslant Ca^{\sigma_*}$, by \eqref{eq:RE2}.
Consequently $K_k\geqslant n_\omega(Ca^{\sigma_*})\geqslant ca^{-\sigma_*/\kappa}$.
Both bounds in \eqref{eq:measure} are independent of the orders of the shifts except for their constants.
Thus we can replace $\sqrt a$ by $a^{\sigma_*}$ in \eqref{eq:arith} and $1/(2\kappa)$ by $\sigma_*/\kappa$ in \eqref{eq:pure}.
For Theorem~\ref{thm:corank} we take the minimum over all $2^r$ selected branches. Write $A(z)$ for the slow action block of $h_{II}(z)$, and recall $V(b,z)=\av{P(\theta,b,z,0)}$.

\begin{proposition}\label{prop:flatV}
Under Theorem~\ref{thm:quant}, suppose for all $b$ and all $\omega\in\operatorname{int}B$, with $z_*=I_*(\omega)$,
\begin{equation}\label{eq:nonpos}
 V_b(b,z_*)=0\quad\Rightarrow\quad
 \operatorname{Spec}(A(z_*)V_{bb}(b,z_*))\subset(-\infty,0].
\end{equation}
There is a $\sigma_0>1/2$ independent of the piece for which \eqref{eq:arith} holds with $a^{\sigma_0}$ and \eqref{eq:pure} with $\sigma_0/\kappa$. One can take $\sigma_0=1$ if $V(b,z_*)$ is independent of $b$ for every $\omega$, or if $A(z_*)$ vanishes identically. In particular, vanishing of $V_{bb}$ at all critical points suffices for the strict gain.
\end{proposition}

\begin{proof}
Use the quotient matrix $N_s$ from Section~\ref{sec:ka}. All nonzero eigenvalues of $\mathrm iN^{\rm f}$ come from this quotient. By \eqref{eq:Gamma},
\[
 \mathcal B=\mathrm i N_s
 =\mathrm i\begin{pmatrix}
 \mathcal{O}(\e)&-\e V_{bb}+\mathcal{O}(\e^2)\\
 A+\mathcal{O}(\e)&\mathcal{O}(\e)
 \end{pmatrix}.
\]
On each critical branch, we deduce from \eqref{eq:KA8} that $h_I(\widehat z)-\bar\omega=\mathcal{O}(\e)$ and $V_b(\widehat b,\widehat z)=\mathcal{O}(\e)$. Thus $\widehat z-z_*=\mathcal{O}(\e)$ by \eqref{eq:twist}. If $A(z_*)=0$ all entries have order at least one. If $V(\cdot,z_*)$ is constant the same holds for $S^{-1}\mathcal B S$ with $S=\diag(\e\Id_r,\Id_r)$.

At independent means, conjugating $\mathcal B/\sqrt\e$ by $\diag(\sqrt\e\Id_r,\Id_r)$ yields the leading matrix $\mathrm i\left(\begin{smallmatrix}0&-V_{bb}\\A&0\end{smallmatrix}\right)$. Since $\mathcal B$ is similar to $-\mathcal B^\top$, its characteristic polynomial is even. Hence the scaled determinant contains only integral powers of $\e$ and
\[
 \det(q\Id_{2r}-\mathcal B/\sqrt\e)
 =P_0(q,b,z)+\mathcal{O}(\e),\quad
 P_0(q,b,z)=\det(q^2\Id_r-A(z)V_{bb}(b,z)).
\]
Substitute the branch and $q=\widehat\mu_i/\sqrt\e$ for a nonzero root. Since $q$ has nonnegative order, we may replace $\widehat z$ by $z_*$ to obtain
\begin{equation}\label{eq:pair-small}
 P_0(q,\widehat b,z_*)=\mathcal{O}(\e),\quad V_b(\widehat b,z_*)=\mathcal{O}(\e).
\end{equation}

Write $\overline B=\prod_j[l_j,u_j]$ and $d(\omega)=\prod_j(\omega_j-l_j)(u_j-\omega_j)$. On $\T^r\times\overline B$ times a closed complex square containing all roots of $P_0$ in its interior, put
\[
 f=|V_b(b,z_*)|^2+|P_0(q,b,z_*)|^2,\quad g=d(\omega)^2(\Re q)^2 .
\]
By \eqref{eq:nonpos}, $f=0$ implies $g=0$, including for $\omega\in\partial B$ where $d=0$. The \L ojasiewicz inequality on this compact semianalytic set yields
\begin{equation}\label{eq:ineq}
 g^M\leqslant C f\quad\text{for some positive integer }M.
\end{equation}
Indeed, rescale $g$ so that it is at most $1/2$. If the inequality failed, there would be a convergent sequence along which $f<g^j$ and $t_j=g\to0^+$. Lemma~\ref{lem:formal-lift} applied at the limit to $f=0$, $g=t$ and the box constraints would produce a convergent arc contradicting the inclusion.

For fixed interior $\omega$, substitute arbitrarily long truncations of $\widehat b,q$ into \eqref{eq:ineq}. Since $f=\mathcal{O}(\e^2)$ by \eqref{eq:pair-small} and $d(\omega)>0$, we obtain $\ord_\e\Re q\geqslant1/M$. Thus $\sigma_0=1/2+1/M$ works on every piece.
\end{proof}

The same family therefore admits every $0<\rho<\sigma_0/(m-1)$ at almost every fixed frequency, including $\rho=1/(2(m-1))$. For $V(b,z_*)=\sum_{i=1}^r(\cos b_i-\cos^3 b_i/3)$, equation~\eqref{eq:pair-small} implies $\sin\widehat b_i=\mathcal{O}(\e^{1/3})$. The upper right block has order at least $5/3$, so scaling by $\diag(\e^{5/6}\Id_r,\Id_r)$ permits $\sigma_0=5/6$. With one slow angle, $h=|I|^2/2$ and $P=V+\e\sin b$, the equilibrium near $\pi$ has $b-\pi=\e^{1/3}(1+o(1))$ and eigenvalues $\pm\sqrt3\,\e^{5/6}(1+o(1))$ of $\mathrm iN_s$. Thus the spectral order $5/6$ is attained.

\stephead{Moving centers in Theorem~\ref{thm:weak}}
The unconditional estimates in that theorem include \eqref{eq:arith} and \eqref{eq:pure}. If \eqref{eq:nonpos} holds at the selected centers, the leading scaled polynomial has only imaginary or zero roots. Each finite $\sigma_*$ belongs to $Q^{-1}\Z$ and exceeds $1/2$. Hence
\[
 \sigma_*\geqslant\frac{1}{2}+\frac{1}{2Q}.
\]
On each piece we can therefore use $a^{\sigma_*}$ in \eqref{eq:arith} when $\sigma_*<+\infty$. Choosing the Diophantine exponents as at the end of Section~\ref{sec:extra}, we obtain the exponent $\rho=1/(2(m-1))$ at almost every fixed frequency even if $Q$ varies from piece to piece. For a common gain it suffices to have \eqref{eq:nonpos} at every solution $h_I(z)=\bar\omega$ for interior frequencies in a finite union of closed action boxes in $D_I$ containing the selected actions in its interior. In the proof of \eqref{eq:ineq} use those boxes, retain $z$ as a variable and take
\[
 f=|h_I(z)-\bar\omega|^2+|V_b(b,z)|^2+|P_0(q,b,z)|^2 .
\]
All three terms have order at least two on the moving branch. If $A$ or $V_{bb}$ vanishes identically in a neighborhood of the centers, the corresponding order-one conclusion also follows. Vanishing at the initial actions alone need not suffice for spectral order one. For example, take $I=(y,v)$, $h=|y|^2/2+v^4/4$ and $P=v-\cos b$. The isolated minimum of $f_\omega$ is at $(\omega,0)$ with $A=0$, whereas the equilibrium at $b=0$ has $v=-\e^{1/3}$ and eigenvalues $\pm\sqrt3\,\e^{5/6}$ of $\mathrm iN_s$.

\section{Examples and remarks}\label{sec:examples}

\subsection{Sharpness of the spectral bound}

The gain $1/M$ can be attained for arbitrarily large $M$ already with two slow angles. Denote them here by $x,y$, put $u=1-\cos x$, $v=1-\cos y$, $w=2-v$, and take $q=2D-1$ with $D\geqslant3$ an integer. Let $h=|I|^2/2$ and
\[
 \begin{aligned}
 F_D'(u)&=[u(2-u)]^{D-1},& G'(v)&=v(2-v),\\
 V&=F_D(u)+G(v)+\frac{1}{4}\sin^2x\,v w^2,& P&=V-\e\sin x.
 \end{aligned}
\]
Since $V_y=\sin y\, w[v(1-\frac{3}{4}\sin^2x)+\frac{1}{2}\sin^2x]$, the equation $V_y=0$ forces $y=0$ or $\pi$ even for real formal branches. Indeed $v,w\geqslant0$ and $1-\frac{3}{4}\sin^2x\geqslant1/4$. There $V_x=\sin^q x$. All four critical points of $V$ have zero Hessian. Since the perturbation is independent of the fast angles and actions, at independent means \eqref{eq:KA7} has $K(\theta)=(\theta,b,z)$, $Y=\Id_{2n}$, $\lambda=-\e P_b$, $a=\bar\omega-z$ and $N_s=\left(\begin{smallmatrix}0&-\e P_{bb}\\\Id_r&0\end{smallmatrix}\right)$. Thus $a=0$ fixes $z=\bar\omega=z_*$ and $\lambda=0$ reduces to $P_b=0$.

On each line $\sin^q x=\e\cos x$ has exactly one real branch at each $x_0=0,\pi$. With $x=x_0+\e^{1/q}\zeta$ the leading equation $\zeta^q=1$ has a unique simple real root. Here $P_{xy}=0$, $P_{xx}$ has order $(q-1)/q$, and $P_{yy}$ equals $\sin^2 x$ on $y=0$ and zero on $y=\pi$. Any three branches include one on $y=0$. Thus $\sigma_*=1/2+1/q$.

The least $M$ in \eqref{eq:ineq} equals $q$. Indeed take $y=0$ and the spectral argument $\sin x$ at a fixed interior frequency and let $x\to0$. Then $P_0=0$ and $f=\sin^{2q}x$, forcing $M\geqslant q$. Conversely, write $\zeta$ for the spectral argument of $P_0$ and put $X=|\sin x|$, $Y=|\sin y|$. Then
\[
 |V_y|\geqslant \frac{Y^3}4+\frac{YX^2 w}2\geqslant\frac{XY^2w}2,\quad
 X^q\leqslant|V_x|+|V_y|,\quad Y^q\leqslant4|V_y|.
\]
We have $\|V_{bb}\|\leqslant C_D(X^2+Y^2)$ and $|\zeta|^2\leqslant\|V_{bb}\|+|P_0(\zeta,b,z_*)|^{1/2}$ by the two factors of $P_0$. Since $q\geqslant5$, raising the last inequality to the $q$th power on the compact set yields
\[
 |\Re\zeta|^{2q}\leqslant C\big(X^{2q}+Y^{2q}+|P_0|^{q/2}\big)
 \leqslant C'\big(|V_b|^2+|P_0|^2\big).
\]
This proves \eqref{eq:ineq} with $M=q$. The example establishes sharpness for the spectral order. In fact these relative equilibria exist for all sufficiently small positive parameters.

\subsection{A completely degenerate average}\label{sec:degenerate-average}

Let $g(s)=2/3-\cos s+\cos^3s/3$ and consider
\[
 \begin{aligned}
 V(b)&=\prod_{j=1}^r g(b_j),\quad
 f(x)=\sum_{k\in\Z^m\setminus\{0\}}e^{-2|k|_1}\cos(k\cdot x),\\
 P(x,b)&=V(b)+f(x)\bigg(2r+\sum_{j=1}^r\sin b_j\bigg).
 \end{aligned}
\]
Here $g'=\sin^3 s$, $g(0)=0$ and $g(\pi)=4/3$.
Since $g(s)=(1-\cos s)^2(2+\cos s)/3$, the critical set of $V$ consists of the coordinate subtori $b_j=0$ and the point $(\pi,\ldots,\pi)$.
At $0$ the factor $g$ and its first two derivatives vanish, while at $\pi$ both derivatives vanish.
Hence $V_{bb}=0$ at every critical point, and Proposition~\ref{prop:flatV} applies for $m\geqslant2$ under \eqref{eq:twist}.
Every nonzero fast Fourier mode occurs in $P$.
One may also set $V\equiv0$, in which case the first average does not distinguish any slow angle.

Writing $I=(y,v)$, we may take $h=|I|^2/2$ or
\[
 h(y,v)=\frac{1}{2}|y|^2+y_1v_1+\frac{1}{2}\sum_{j=2}^r v_j^2 .
\]
In the second example the slow action block is singular, whereas $\det h_{II}=-1$.
The choice $y_1=0$, $y_i=\omega_i$ for $2\leqslant i\leqslant m$, $v_1=\omega_1$ and $v_j=0$ for $2\leqslant j\leqslant r$ satisfies \eqref{eq:twist}.

\subsection{Examples with a singular Hessian}\label{sec:singular-examples}

Some condition on the integrable part is essential in Theorems~\ref{thm:main} and~\ref{thm:quant}.
Indeed, write $I=(y,v)$ as in Section~\ref{sec:degenerate-average}.
For $h=|y|^2/2$ and $P=v_1$ the equation $\dot\beta_1=\e$ would require
$D_\omega g_1(\theta)=\e$ for a periodic slow angular displacement $g_1$.
Averaging this identity yields a contradiction.

Take $y\in\R^m$, $v\in\R^r$ and $I_*(\omega)=(\omega,0)$. In the
first two examples the perturbation can be any fixed analytic
function as in Theorem~\ref{thm:weak}, including the example in
Section~\ref{sec:degenerate-average} for which the Hessian of the averaged
potential vanishes at every critical point.

In all three examples the zero level is transverse to each sufficiently small sphere about the center whenever they meet.
In fact $f_\omega$ is a sum of homogeneous polynomials in disjoint groups of centered variables. In each group of degree $d$ take the radial vector field divided by $d$.
Their sum $X$ satisfies $Xf_\omega=f_\omega$ and $X(z)\cdot(z-z_*)>0$ for $z\ne z_*$. A critical point of the restriction to the sphere on the zero level would therefore be a critical point of $f_\omega$.

\begin{example}
Let $d_j\geqslant2$ be integers and $\sigma_j\in\{1,-1\}$. Set
\[
 h(y,v)=\frac{1}{2}|y|^2+\sum_{j=1}^r\frac{\sigma_j v_j^{2d_j}}{2d_j}.
\]
At the prescribed centers the full Hessian has rank $m$. The
gradient of $f_\omega$ is
$(y-\omega,(\sigma_jv_j^{2d_j-1})_{j=1}^r)$, with an isolated zero
at $(\omega,0)$. The homotopy
$\sigma_j((1-s)v_j^{2d_j-1}+sv_j)$, $0\leqslant s\leqslant1$,
keeps the zero isolated and fixed. Homotopy invariance (see Mawhin~\cite{Maw04}) implies that the local degree is
$\prod_{j=1}^r\sigma_j$. By \eqref{eq:RFC1}, condition \eqref{eq:AC0}
holds for every choice of signs.
\end{example}

\begin{example}
For $r\geqslant3$ consider
\[
 h(y,v)=\frac{1}{2}|y|^2+v_1(v_2^2+v_3^2-v_1^2)+\sum_{j=4}^r v_j^4 .
\]
The gradient of the cubic term in its three variables is
$(v_2^2+v_3^2-3v_1^2,2v_1v_2,2v_1v_3)$. It vanishes only at zero.
Simultaneously reversing the signs of these three variables leaves
the gradient unchanged and reverses the orientation of the domain.
The local degree is consequently zero. Again the Hessian has rank
$m$ at the center.

In the ball $D$, contract $y-\omega$ and $v_4,\ldots,v_r$ linearly
to zero. Both $f_\omega$ and the distance to the center are
nonincreasing, so the contraction preserves $D_+$ and $D_-$. For
the remaining homogeneous cubic, the positive sublevel set $D_+$
is star-shaped about zero. The negative sublevel set $D_-$ has
at least two components for all sufficiently small $\delta>0$.
Indeed, the cubic is negative on the positive $v_1$-axis and also
where $v_1<0$ and $v_2^2+v_3^2>v_1^2$, while it vanishes on
$v_1=0$. These two regions meet $D_-$ if the ball is fixed before
choosing $\delta$. The exact sequence
\[
 H^0(D_+)\to H^0(D_-)\to H^1(D_+,D_-)
\]
shows that $H^1(D_+,D_-)\ne0$. Thus \eqref{eq:AC0} also covers
critical points of degree zero.
\end{example}

\begin{example}
Isolation of the critical point alone is insufficient. For any
$r\geqslant1$ take
\[
 h(y,v)=\frac{1}{2}|y|^2+\frac{1}{3}v_1^3+\frac{1}{2}\sum_{j=2}^r v_j^2,\quad
 P(x,\beta,y,v)=v_1+\sum_{j=1}^r\cos\beta_j .
\]
Each $(\omega,0)$ is an isolated critical point of $f_\omega$,
the kernel of $h_{II}$ is one-dimensional and the slow angular
Hessian of the averaged potential is invertible at all its critical
points. However, the equation $\dot\beta_1=v_1^2+\e$ would require
a periodic lift of the first slow angle along the asserted embedding
to satisfy
\[
 0=\av{D_\omega\beta_1}=\av{v_1^2}+\e>0 .
\]
Contracting the variables with positive quadratic terms to zero
retracts $(D_+,D_-)$ onto a pair of nested nonempty intervals.
Its relative cohomology is zero. This example rules out replacing
\eqref{eq:AC0} by mere isolation in the general theorem.
\end{example}

\begin{remark}
If zero-dimensional tori are included, $m=0$ leads to a problem about equilibria. In this case we apply the descent argument of Theorem~\ref{thm:FC} under the isolation and boundary hypotheses on $D$ and condition \eqref{eq:AC0} on $\T^r\times D$ with $f=h-h(z_*)$, $g=H_\e-h(z_*)$ and $E=\langle\nabla g,P\nabla g\rangle$, where $P$ is the matrix of the descent flow in that proof. Since $g\to f$ in $C^1$, the band $|f|\leqslant\delta$ lies in $|g|\leqslant2\delta$ for small $\e$, and boundary transversality excludes zeros of $E$ on $\T^r\times\partial D$ in the latter band.
For fixed small $\e$ suppose the band $|g|\leqslant2\delta$ contains at most $r$ equilibria. Choose each $\beta_i$ outside their $i$th angular coordinates. As $T\to+\infty$, the $r+1$ points in the middle thirds have limiting equilibria along a subsequence, since $|f|\leqslant\delta$ there and $E\leqslant C/T$. Equal limiting values for consecutive points would force the integral of $E$ over $[iT,iT+1]$ to tend to zero, yielding an equilibrium with $i$th angle $\beta_i$ as before. The limiting values must therefore be distinct, a contradiction.
Thus there are at least $r+1$ equilibria in the band. By compactness, isolation and $C^1$ convergence to the unperturbed Hamiltonian, these equilibria approach the resonant fiber as $\e\to0^+$.
\end{remark}

\section*{Declaration of AI use}
The authors developed the mathematical ideas underlying this work and, in particular, played a crucial role in simplifying the proof presented in the first version of the manuscript. In preparing the manuscript, they used ChatGPT (OpenAI, GPT-6) to assist with mathematical calculations, verification of the arguments, and language polishing. The authors take full responsibility for the correctness of the mathematical arguments.


\begin{thebibliography}{CKLY00}

\bibitem[Arn89]{Arn89}
V. Arnold,
Mathematical Methods of Classical Mechanics.
Second edition, Graduate Texts in Mathematics 60, Springer, New York, 1989.
\url{https://doi.org/10.1007/978-1-4757-2063-1}

\bibitem[AS25]{AS25}
T. Alazard, C. Shao,
Paracomposition operators and paradifferential reducibility.
Preprint, \url{https://arxiv.org/abs/2410.17211v2}

\bibitem[AS26]{AS26}
T. Alazard, C. Shao,
KAM via standard fixed point theorems.
Forum Math. Sigma 14 (2026), e72, pp.~1--42.
\url{https://doi.org/10.1017/fms.2026.10207}

\bibitem[BCR98]{BCR98}
J. Bochnak, M. Coste, M. Roy,
Real Algebraic Geometry.
Ergebnisse der Mathematik und ihrer Grenzgebiete, 3. Folge, 36, Springer, Berlin, 1998.
\url{https://doi.org/10.1007/978-3-662-03718-8}

\bibitem[BPR06]{BPR06}
S. Basu, R. Pollack, M. Roy,
Algorithms in Real Algebraic Geometry.
Second edition, Algorithms and Computation in Mathematics 10, Springer, Berlin, 2006.
\url{https://doi.org/10.1007/3-540-33099-2}

\bibitem[BK87]{BK87}
D. Bernstein, A. Katok,
Birkhoff periodic orbits for small perturbations of completely integrable Hamiltonian systems with convex Hamiltonians.
Invent. Math. 88 (1987), pp.~225--241.
\url{https://doi.org/10.1007/BF01388907}

\bibitem[Che96]{Che96}
C. Cheng,
Birkhoff--Kolmogorov--Arnold--Moser tori in convex Hamiltonian systems.
Comm. Math. Phys. 177 (1996), pp.~529--559.
\url{https://doi.org/10.1007/BF02099537}

\bibitem[Che99]{Che99}
C. Cheng,
Lower dimensional invariant tori in the regions of instability for nearly integrable Hamiltonian systems.
Comm. Math. Phys. 203 (1999), pp.~385--419.
\url{https://doi.org/10.1007/s002200050618}

\bibitem[CW99]{CW99}
C. Cheng, S. Wang,
The surviving of lower dimensional tori from a resonant torus of Hamiltonian systems.
J. Differential Equations 155 (1999), pp.~311--326.
\url{https://doi.org/10.1006/jdeq.1998.3586}

\bibitem[CZ21]{CZ21}
C. Cheng, M. Zhou,
Residues of destructed resonance torus.
J. Dynam. Differential Equations 33 (2021), pp.~1515--1530.
\url{https://doi.org/10.1007/s10884-021-09987-z}

\bibitem[CKLY00]{CKLY00}
F. Cong, T. K\"upper, Y. Li, J. You,
KAM-Type Theorem on Resonant Surfaces for Nearly Integrable Hamiltonian Systems.
J. Nonlinear Sci. 10 (2000), pp.~49--68.
\url{https://doi.org/10.1007/s003329910003}

\bibitem[Con78]{Con78}
J. Conway,
Functions of One Complex Variable I.
Second edition, Graduate Texts in Mathematics 11, Springer, New York, 1978.
\url{https://doi.org/10.1007/978-1-4612-6313-5}

\bibitem[CFG13]{CFG13}
L. Corsi, R. Feola, G. Gentile,
Lower-dimensional invariant tori for perturbations of a class of non-convex Hamiltonian functions.
J. Stat. Phys. 150 (2013), pp.~156--180.
\url{https://doi.org/10.1007/s10955-012-0682-8}

\bibitem[CG08]{CG08}
L. Corsi, G. Gentile,
Melnikov theory to all orders and Puiseux series for subharmonic solutions.
J. Math. Phys. 49 (2008), 112701.
\url{https://doi.org/10.1063/1.3009574}

\bibitem[CG12]{CG12}
L. Corsi, G. Gentile,
Oscillator synchronisation under arbitrary quasi-periodic forcing.
Comm. Math. Phys. 316 (2012), pp.~489--529.
\url{https://doi.org/10.1007/s00220-012-1548-2}

\bibitem[CG17]{CG17}
L. Corsi, G. Gentile,
Resonant tori of arbitrary codimension for quasi-periodically forced systems.
NoDEA Nonlinear Differential Equations Appl. 24 (2017), Paper No.~3.
\url{https://doi.org/10.1007/s00030-016-0425-7}

\bibitem[Dem12]{Dem12}
J. Demailly,
Complex Analytic and Differential Geometry.
Online monograph, 2012.
\url{https://people.math.harvard.edu/~demarco/Math274/Demailly_ComplexAnalyticDiffGeom.pdf}

\bibitem[Dol80]{Dold}
A. Dold,
Lectures on Algebraic Topology.
Second edition, Grundlehren der mathematischen Wissenschaften 200, Springer, Berlin, 1980.
Reprinted in Classics in Mathematics, 1995.
\url{https://doi.org/10.1007/978-3-642-67821-9}

\bibitem[Fon19]{Fon19}
A. Fonda,
Generalizing the Lusternik--Schnirelmann critical point theorem.
Bull. Lond. Math. Soc. 51 (2019), pp.~25--33.
\url{https://doi.org/10.1112/blms.12205}

\bibitem[GG02]{GG02}
G. Gallavotti, G. Gentile,
Hyperbolic low-dimensional invariant tori and summations of divergent series.
Comm. Math. Phys. 227 (2002), pp.~421--460.
\url{https://doi.org/10.1007/s002200200599}

\bibitem[GGG06]{GGG06}
G. Gallavotti, G. Gentile, A. Giuliani,
Fractional Lindstedt series.
J. Math. Phys. 47 (2006), 012702.
\url{https://doi.org/10.1063/1.2157052}

\bibitem[Gen07]{Gen07}
G. Gentile,
Degenerate lower-dimensional tori under the Bryuno condition.
Ergodic Theory Dynam. Systems 27 (2007), pp.~427--457.
\url{https://doi.org/10.1017/S0143385706000757}

\bibitem[GG05]{GG05}
G. Gentile, G. Gallavotti,
Degenerate elliptic resonances.
Comm. Math. Phys. 257 (2005), pp.~319--362.
\url{https://doi.org/10.1007/s00220-005-1325-6}

\bibitem[HLY06]{HLY06}
Y. Han, Y. Li, Y. Yi,
Degenerate lower-dimensional tori in Hamiltonian systems.
J. Differential Equations 227 (2006), pp.~670--691.
\url{https://doi.org/10.1016/j.jde.2006.02.006}

\bibitem[Hat02]{Hat02}
A. Hatcher,
Algebraic Topology.
Cambridge University Press, Cambridge, 2002.
\url{https://pi.math.cornell.edu/~hatcher/AT/AT.pdf}

\bibitem[JV97]{JV97}
A. Jorba, J. Villanueva,
On the persistence of lower dimensional invariant tori under quasi-periodic perturbations.
J. Nonlinear Sci. 7 (1997), pp.~427--473.
\url{https://doi.org/10.1007/s003329900036}

\bibitem[KP03]{KP03}
T. Kappeler, J. P\"oschel,
KdV \& KAM.
Ergebnisse der Mathematik und ihrer Grenzgebiete, 3. Folge, 45, Springer, Berlin, 2003.
\url{https://doi.org/10.1007/978-3-662-08054-2}

\bibitem[Ked01]{Ked98}
K. Kedlaya,
The Algebraic Closure of the Power Series Field in Positive Characteristic.
Proc. Amer. Math. Soc. 129 (2001), pp.~3461--3470.
\url{https://doi.org/10.1090/S0002-9939-01-06001-4}

\bibitem[LY03]{LY03}
Y. Li, Y. Yi,
A quasi-periodic Poincar\'e's theorem.
Math. Ann. 326 (2003), pp.~649--690.
\url{https://doi.org/10.1007/s00208-002-0399-0}

\bibitem[LY05]{LY05}
Y. Li, Y. Yi,
On Poincar\'e--Treshchev tori in Hamiltonian systems.
In: EQUADIFF 2003.
World Scientific, Hackensack, NJ, 2005, pp.~136--151.
\url{https://doi.org/10.1142/9789812702067_0013}

\bibitem[MX23]{MX23}
Z. Ma, J. Xu,
Response solutions for completely degenerate oscillators under arbitrary quasi-periodic perturbations.
Comm. Math. Phys. 402 (2023), pp.~1--33.
\url{https://doi.org/10.1007/s00220-023-04719-4}

\bibitem[Maw04]{Maw04}
J. Mawhin,
A Simple Approach to Brouwer Degree Based on Differential Forms.
Adv. Nonlinear Stud. 4 (2004), pp.~535--548.
\url{https://doi.org/10.1515/ans-2004-0409}

\bibitem[Mil63]{Mil63}
J. Milnor,
Morse Theory.
Annals of Mathematics Studies 51, Princeton University Press, Princeton, NJ, 1963.
\url{https://doi.org/10.1515/9781400881802}

\bibitem[NWL23]{NWL23}
X. Niu, K. Wang, Y. Li,
Resonance conjecture via weak KAM theory.
J. Math. Pures Appl. 172 (2023), pp.~139--163.
\url{https://doi.org/10.1016/j.matpur.2023.01.006}

\bibitem[PK11]{PK11}
P. Plotnikov, I. Kuznetsov,
Kolmogorov's theorem for low-dimensional invariant tori of Hamiltonian systems.
Dokl. Math. 84 (2011), pp.~498--501.
\url{https://doi.org/10.1134/S106456241104017X}

\bibitem[Poi90]{Poi90}
H. Poincar\'e,
Sur le probl\`eme des trois corps et les \'equations de la dynamique.
Acta Math. 13 (1890), pp.~1--270.
\url{https://henripoincarepapers.univ-nantes.fr/chp/hp-pdf/hp1890am.pdf}

\bibitem[Poi92]{Poi92}
H. Poincar\'e,
Les m\'ethodes nouvelles de la m\'ecanique c\'eleste.
Tome I, Gauthier-Villars et Fils, Paris, 1892.
\url{https://henripoincarepapers.univ-nantes.fr/chp/hp-pdf/hp1892mn.pdf}

\bibitem[QJL23]{QJL23}
W. Qian, S. Ji, Y. Li,
Lower dimensional invariant tori for multi-scale Hamiltonian systems.
Preprint, 2023.
\url{https://doi.org/10.48550/arXiv.2309.03463}

\bibitem[QLY24]{QLY24}
W. Qian, Y. Li, X. Yang,
Quasiperiodic Poincar\'e persistence at high degeneracy.
Adv. Math. 436 (2024), 109399.
\url{https://doi.org/10.1016/j.aim.2023.109399}

\bibitem[Rob02]{Rob02}
J. Robbin,
Lusternik Schnirelman and Cup Length.
Lecture notes, 2002.
\url{https://people.math.wisc.edu/~jwrobbin/761dir/cuplength.pdf}

\bibitem[Sar42]{Sar42}
A. Sard,
The measure of the critical values of differentiable maps.
Bull. Amer. Math. Soc. 48 (1942), pp.~883--890.
\url{https://doi.org/10.1090/S0002-9904-1942-07811-6}

\bibitem[SS05]{SS05}
E. Stein, R. Shakarchi,
Real Analysis: Measure Theory, Integration, and Hilbert Spaces.
Princeton Lectures in Analysis III, Princeton University Press, Princeton, NJ, 2005.
\url{https://doi.org/10.1515/9781400835560}

\bibitem[Tre91]{Tre91}
D. Treshch\"ev,
The mechanism of destruction of resonance tori of Hamiltonian systems.
Math. USSR-Sb. 68 (1991), pp.~181--203.
\url{https://doi.org/10.1070/SM1991v068n01ABEH001371}

\bibitem[Tru25]{Tru25}
F. Trujillo,
Surviving lower-dimensional tori of an invariant resonant torus with any number of resonances.
Trans. Amer. Math. Soc. 378 (2025), pp.~6975--7008.
\url{https://doi.org/10.1090/tran/9380}

\bibitem[XLJ26]{XLJ26}
J. Xing, Y. Li, S. Ji,
Averaging method for quasi-periodic response solutions.
Math. Ann. 394 (2026), Paper No.~16.
\url{https://doi.org/10.1007/s00208-026-03328-5}

\end{thebibliography}
\end{document}